\documentclass[11pt,a4paper]{article}
\usepackage[margin=27mm]{geometry}
\usepackage[T1]{fontenc}
\usepackage{lmodern,microtype}
\usepackage{amsmath,amssymb,amsthm,mathtools,bm}
\usepackage{booktabs,tabularx,array,enumitem}
\usepackage{aliascnt}
\usepackage[dvipsnames]{xcolor}
\usepackage{pict2e}
\usepackage{float}
\usepackage[colorlinks=true,linkcolor=MidnightBlue,citecolor=MidnightBlue,urlcolor=MidnightBlue]{hyperref}
\usepackage[nameinlink,noabbrev]{cleveref}
\hypersetup{
 pdftitle={Feasible Descent with Explicit Energy Control for Phase-Field Compliance Optimization},
 pdfsubject={Bounds, exact volume, original energy dissipation, and discrete KKT convergence},
 pdfkeywords={phase-field, topology optimization, mass lumping, explicit step, KKT, SIMP}
}
\allowdisplaybreaks[2]
\setlist[enumerate]{itemsep=3pt,topsep=5pt}
\setlist[itemize]{itemsep=3pt,topsep=5pt}
\numberwithin{equation}{section}
\newtheorem{theorem}{Theorem}[section]
\newaliascnt{lemma}{theorem}
\newtheorem{lemma}[lemma]{Lemma}
\aliascntresetthe{lemma}
\newaliascnt{proposition}{theorem}
\newtheorem{proposition}[proposition]{Proposition}
\aliascntresetthe{proposition}
\newaliascnt{corollary}{theorem}
\newtheorem{corollary}[corollary]{Corollary}
\aliascntresetthe{corollary}
\theoremstyle{definition}
\newaliascnt{assumption}{theorem}
\newtheorem{assumption}[assumption]{Assumption}
\aliascntresetthe{assumption}
\theoremstyle{remark}
\newaliascnt{remark}{theorem}
\newtheorem{remark}[remark]{Remark}
\aliascntresetthe{remark}
\crefname{theorem}{Theorem}{Theorems}
\crefname{lemma}{Lemma}{Lemmas}
\crefname{proposition}{Proposition}{Propositions}
\crefname{corollary}{Corollary}{Corollaries}
\crefname{assumption}{Assumption}{Assumptions}
\crefname{remark}{Remark}{Remarks}
\Crefname{theorem}{Theorem}{Theorems}
\Crefname{lemma}{Lemma}{Lemmas}
\Crefname{proposition}{Proposition}{Propositions}
\Crefname{corollary}{Corollary}{Corollaries}
\Crefname{assumption}{Assumption}{Assumptions}
\Crefname{remark}{Remark}{Remarks}
\newcommand{\R}{\mathbb R}
\newcommand{\Cmat}{\mathbb C}
\newcommand{\E}{E}
\newcommand{\Kset}{\mathcal K}
\newcommand{\V}{\mathcal V}
\newcommand{\one}{\bm 1}
\newcommand{\dd}{\,\mathrm d}
\newcommand{\eps}{\varepsilon}
\newcommand{\strain}{\mathcal E}
\newcommand{\norm}[1]{\left\|#1\right\|}
\newcommand{\clip}{\operatorname{clip}}
\newcommand{\dist}{\operatorname{dist}}
\newcommand{\argmin}{\operatorname*{arg\,min}}
\newcommand{\diag}{\operatorname{diag}}
\newcommand{\qph}{q_{\mathrm{ph}}}
\newcommand{\brec}{b_{\mathrm{rec}}}
\newcommand{\cdoi}[1]{\href{https://doi.org/#1}{doi:\nolinkurl{#1}}}

\title{Feasible Descent with Explicit Energy Control\\
for Phase-Field Compliance Optimization}
\author{Guanghua Ji\thanks{School of Mathematical Sciences, Beijing Normal University}}
\begin{document}
\maketitle
\begin{abstract}
We consider a phase-field approach to structural topology optimization that
minimizes a regularized compliance functional subject to linear elasticity,
a prescribed material volume, and pointwise bounds on the phase-field
variable. The implicit dependence of the compliance on the design variable
poses a challenge in developing energy-dissipative algorithms without
additional elasticity solves.
We propose a feasible descent method combining mass-lumped finite elements,
weighted projection, and explicit step-size control. Computable directional
remainder bounds for the reduced compliance are derived using tangent and
complementary-energy estimates, covering both convex and general smooth
positive scalar material interpolations. The one-state implementation
requires only one elasticity solve per design update, without trial-state
solves.
The method preserves the discrete volume and bound constraints and
guarantees sufficient decrease of the original reduced energy under exact
state solves. Every accumulation point is shown to satisfy the discrete
Karush--Kuhn--Tucker conditions, and convergence of the entire sequence is
established under the Kurdyka--\L ojasiewicz property. Numerical experiments
demonstrate the structure-preserving properties of the method and the
computational advantages of the rational tangent estimate.
\end{abstract}
\noindent\textbf{Keywords:} phase-field topology optimization; compliance minimization; feasible descent; energy dissipation; explicit step-size control.

\section{Introduction}
Structural topology optimization aims to determine the distribution and
connectivity of material within a prescribed design domain so as to
optimize structural performance under given loads and design constraints.
A representative problem is minimum compliance design, which seeks a
stiff structure with a prescribed amount of material. Since the
homogenization-based formulation of Bends\o e and Kikuchi~\cite{BendsoeKikuchi1988},
numerous approaches have been developed, including density-based
interpolation, level-set, topological-derivative, and phase-field
methods. Among density-based methods, the solid isotropic material with
penalization (SIMP) model is particularly widely used for representing
the dependence of elastic stiffness on material density~\cite{BendsoeSigmund1999}.
We refer to \cite{SigmundMaute2013} for a comparative review of these
approaches.

The phase-field approach represents the solid and void regions by a
continuous design variable taking values between two pure phases. An
interfacial regularization of Ginzburg--Landau type penalizes intermediate
densities and controls the cost of creating material interfaces. Its
connection to perimeter regularization follows from the variational
theory of diffuse interfaces~\cite{Modica1987}. In this formulation,
topological changes can be accommodated on a fixed computational domain
without explicitly tracking the moving material boundary. Early
applications include the treatment of design-dependent loads by
Bourdin and Chambolle~\cite{BourdinChambolle2003}, the variational
phase-transition formulation of Wang and Zhou~\cite{WangZhou2004},
the relaxation of local stress-constrained design problems by Burger and
Stainko~\cite{BurgerStainko2006}, and the reaction--diffusion approach of
Takezawa et al.~\cite{Takezawa2010}.
For compliance minimization, Blank et al.~\cite{Blank2012} proposed
Allen--Cahn- and Cahn--Hilliard-type descent dynamics associated with
the $L^2$ and $H^{-1}$ metrics, respectively. Wallin and
Ristinmaa~\cite{WallinRistinmaa2013} treated the double-obstacle problem
with a global volume constraint using Howard's algorithm. The relation
between diffuse- and sharp-interface first-order optimality conditions
was further investigated by Blank et al.~\cite{BlankEtAl2014} through
formal matched asymptotic expansions.

Substantial progress has also been made on the numerical treatment of
the resulting optimization problems. Blank and
Rupprecht~\cite{BlankRupprecht2017} developed a variable-metric projected
gradient framework with Armijo backtracking and established its
convergence in a Banach-space setting, with applications to phase-field
structural optimization. Nodal finite element approximations and
semi-implicit time discretizations were investigated by Hu et
al.~\cite{HuLiJi2018}. More recently, Jin et al.~\cite{JinLiXuZhu2024}
developed an adaptive finite element algorithm driven by residual
estimators for both the elasticity equation and the design optimality
condition; they established subsequential convergence to a solution of
the continuous first-order optimality system. These developments address
important but distinct issues, including the choice of descent metric,
constraint enforcement, and efficient spatial resolution of the material
interface.

\paragraph{Model problem.}
We focus on phase-field compliance optimization governed by linear
elasticity with fixed loads. Let $\Omega\subset\R^d$ ($d=2,3$) be a
bounded Lipschitz design domain with boundary partition
$\partial\Omega=\overline{\Gamma_D}\cup\overline{\Gamma_N}$, where the
clamped part $\Gamma_D$ has positive boundary measure. The phase field
$\phi:\Omega\to[a,b]$ represents the material distribution, with $a$
and $b$ corresponding to the void and solid phases, respectively.
For the displacement $\mathbf{u}:\Omega\to\R^d$, we use the
constitutive relation
\begin{equation}
 \strain(\mathbf{u})=\frac12\bigl(\nabla\mathbf{u}
                              +(\nabla\mathbf{u})^T\bigr),\qquad
 \Cmat(\phi)=c(\phi)\Cmat_0,\qquad
 0<c_*\le c(s)\le c^*\quad(s\in[a,b]),
 \label{eq:intro-constitutive}
\end{equation}
where $\Cmat_0$ is a fixed fourth-order elasticity tensor that is
self-adjoint and positive definite on symmetric matrices, and $c$ is a
positive scalar material interpolation function. The small positive
stiffness of the void phase ensures coercivity on the entire design
domain. Given a body force $\mathbf{f}$ and a boundary traction
$\mathbf{t}$, both independent of $\phi$, the elastic equilibrium
equations read
\begin{equation}
 \left\{\begin{aligned}
 -\nabla\!\cdot\bigl(\Cmat(\phi)\strain(\mathbf{u})\bigr)&=\mathbf{f}
     &&\text{in }\Omega,\\
 \mathbf{u}&=\mathbf{0}&&\text{on }\Gamma_D,\\
 \bigl(\Cmat(\phi)\strain(\mathbf{u})\bigr)\mathbf{n}&=\mathbf{t}
     &&\text{on }\Gamma_N.
 \end{aligned}\right.
 \label{eq:intro-elastic-strong}
\end{equation}
Let $\V=\{\mathbf v\in H^1(\Omega;\R^d):
\mathbf v|_{\Gamma_D}=\mathbf 0\}$. The weak formulation of
\cref{eq:intro-elastic-strong} seeks $\mathbf u(\phi)\in\V$ such that
\begin{equation}
 a_\phi(\mathbf u(\phi),\mathbf v)=\ell(\mathbf v)
 \qquad\text{for all }\mathbf v\in\V,
 \label{eq:state-cont}
\end{equation}
where
\[
\begin{aligned}
 a_\phi(\mathbf u,\mathbf v)&=
 \int_\Omega c(\phi)\strain(\mathbf u):\Cmat_0:\strain(\mathbf v)\dd x,\\
 \ell(\mathbf v)&=\int_\Omega\mathbf f\cdot\mathbf v\dd x+
 \int_{\Gamma_N}\mathbf t\cdot\mathbf v\dd s.
\end{aligned}
\]
The reduced compliance $C(\phi)=\ell(\mathbf{u}(\phi))$ measures the work
of the prescribed loads at elastic equilibrium. We add the interfacial
energy and express the two pointwise bounds by a single constraint
function:
\begin{equation}
 \begin{aligned}
 \E(\phi)&=C(\phi)+\frac{\gamma\eps}{2}
         \int_\Omega|\nabla\phi|^2\dd x
        +\frac{\gamma}{\eps}\int_\Omega\Psi_0(\phi)\dd x,\\
 \chi(s)&=(s-a)(b-s),\qquad
 \chi(s)\ge0\ \Longleftrightarrow\ a\le s\le b.
 \end{aligned}
 \label{eq:intro-energy-box}
\end{equation}
Here $\gamma>0$ controls the strength of the interfacial regularization,
$\eps>0$ determines its characteristic width, and $\Psi_0$ is the
finite part of the phase-field potential. On $[-1,1]$, the
double-obstacle and quartic double-well choices are
$\Psi_0(s)=(1-s^2)/2$ and $\Psi_0(s)=(1-s^2)^2/4$, respectively.
On $[0,1]$ we use $\Psi_0(s)=s(1-s)$ in the numerical experiments.
The pointwise constraint incorporates the obstacle and is also
retained for the double well. With
$a|\Omega|<m_0<b|\Omega|$, the optimization problem is
\begin{equation}
 \boxed{\ \min_{\phi\in H^1(\Omega)}\ \E(\phi)\ }
 \quad\text{subject to}\quad
 \left\{\begin{aligned}
 a_\phi(\mathbf{u}(\phi),\mathbf{v})&=\ell(\mathbf{v})
                  &&(\mathbf{v}\in\V),\\
 \int_\Omega\phi\dd x&=m_0,\\
 \chi(\phi(\mathbf{x}))&\ge0&&\text{for a.e. }\mathbf{x}\in\Omega.
 \end{aligned}\right.
 \label{eq:intro-optimization}
\end{equation}
The volume and bound constraints are imposed exactly, rather than
replaced by penalty terms. For $[a,b]=[0,1]$, the prescribed material
volume fraction is $m_0/|\Omega|$.

\paragraph{Numerical challenges and related structure-preserving methods.}
Energy stability is central to the design of efficient optimization
algorithms based on gradient flows. Yu et al.~\cite{YuWangXiaLi2021}
proposed first- and second-order energy-stable schemes for a modified
Allen--Cahn model with penalty terms for structural topology optimization.
For the geometrically nonlinear elasticity problem, Li et
al.~\cite{LiYangZhu2025} established energy stability of a generalized
stabilized semi-implicit gradient flow. Related stabilized schemes for
diffusion-constrained optimization were analyzed in
\cite{LiYangZhu2026}. A stress-based reformulation and a monotone
alternating strategy for structural design with an augmented volume
constraint were also proposed in the preprint~\cite{FutuanLi2023}.
These studies illustrate different ways of controlling objective
functionals; energy stability of a penalized or modified energy should,
however, be distinguished from sufficient decrease of the original
reduced objective on an exactly feasible set.

The simultaneous enforcement of pointwise bounds, exact volume, and
energy dissipation has motivated several predictor--corrector
approaches. For example, the Lagrange-multiplier framework of Cheng and
Shen~\cite{ChengShen2022} and the projection approach of Tong and
Cai~\cite{TongCai2024} enforce physical constraints for evolution
equations; the more recent preprint of Cheng et
al.~\cite{ChengWangZhao2025LMM} uses successive corrections for bounds and
energy dissipation in gradient flows. Improved scalar auxiliary
variable methods also address original-energy stability
\cite{ChenWangZhao2025}. These techniques provide useful ideas, but
a constraint correction alone need not decrease the nonlocal reduced
compliance. Of particular relevance is the recent work of Chen et
al.~\cite{ChenDong2026}, which addresses bounds, exact volume, and
monotonic objective decay for structural topology optimization through
operator splitting, Lagrange multipliers, and an energy correction.
When the latter is activated, its iterative scalar correction involves
evaluating the objective at candidate designs through new elasticity
solves (see Algorithm~2 of the authors' preprint). Their method also
addresses design-dependent body forces, whereas the main algorithm
studied here treats fixed loads.

The difficulty in \cref{eq:intro-optimization} is that the compliance
depends implicitly on the design through the elastic equilibrium.
Although its first derivative can be evaluated from the current
displacement without an additional adjoint solve for fixed loads, the
nonlinear change of the true reduced compliance after a finite design
update cannot be inferred from the directional derivative alone.
Classical projected-gradient methods may therefore require multiple
trial-state elasticity solves during a line search. In particular, a
scheme that decreases a frozen-state or auxiliary energy does not
automatically decrease the original objective at the updated equilibrium.
This motivates the following question: can one retain exact feasibility
and rigorously control the original energy decrease while selecting the
step solely from the current elastic state and local material data?

\paragraph{Main contributions.}
We develop a feasible descent method with explicit energy control for
\cref{eq:intro-optimization}. The proposed method is related to
established projected-gradient and conservative approximation
frameworks~\cite{BlankRupprecht2017,Svanberg2002} and to
complementary-energy compliance approximations~\cite{Peeters2018}.
Our emphasis is not on introducing a new projection principle but on
constructing computable certificates for a finite design update, so that
an admissible step is obtained before solving the updated state equation.
The main contributions are as follows.
\begin{enumerate}
 \item \emph{Feasibility and sufficient decrease.}
 Mass-lumped finite elements and a weighted projection yield a descent
 direction in the box--volume admissible set. Relaxation along the
 feasible segment preserves both constraints exactly, and the step-size
 certificate guarantees sufficient decrease of the original discrete
 reduced energy under exact state solves.
 \item \emph{Explicit directional compliance control.}
 An exact remainder identity for affine stiffness and loads leads to a
 rational bound for the compliance increment. For fixed loads, a
 computable local stress coefficient avoids a separate global sensitivity
 solve; its gap relative to the sharper sensitivity-based coefficient
 is quantified. Retaining the step-size dependence of the bound and
 signed phase-potential curvature yields a closed-form largest certified
 step on the prescribed admissible interval, instead of repeated
 trial-state elasticity solves.
 \item \emph{Nonlinear material interpolation.}
 A tangent-stiffness minorant extends the rational certificate to
 positive convex material laws, including SIMP. A complementary-energy
 bound based on local reciprocal curvature treats general positive
 $C^2$ scalar laws without a convexity assumption. Independently valid
 step candidates can be combined by choosing the larger one.
 \item \emph{Solvability and convergence.}
 At a fixed mesh, every nonstationary iterate admits a positive
 certified step. Under the stated assumptions the projected-gradient
 residual converges to zero, and every accumulation point is a discrete
 Karush--Kuhn--Tucker (KKT) point. A Kurdyka--\L ojasiewicz argument
 further establishes finite length and convergence of the entire
 sequence under an additional KL hypothesis, satisfied in particular
 by integer SIMP laws and polynomial phase potentials.
\end{enumerate}
The one-state implementation uses one linear elasticity solve per
accepted design update, in addition to initialization, with no
trial-state or sensitivity solve needed for step selection. An optional
sensitivity solve can provide a tighter coefficient. This is a
per-update cost guarantee rather than a mesh- or contrast-independent
complexity estimate; the reciprocal-curvature certificate can remain
restrictive at high material contrast.

The remainder of this paper is organized as follows.
\Cref{sec:model} derives the first-order optimality conditions and
relates the constrained $L^2$ gradient flow to the projected descent direction. \Cref{sec:discrete} introduces the finite element
discretization, the discrete KKT system, and the feasible projection.
\Cref{sec:remainder,sec:nonlinear} derive the directional energy
certificates and extend them to nonlinear material interpolation.
\Cref{sec:algorithm} establishes structure preservation and convergence
of the resulting algorithm. Finally, \cref{sec:numerics} examines the
numerical performance of the different certificates.

\section{First-order optimality conditions and constrained \texorpdfstring{$L^2$}{L2} gradient flow}
\label{sec:model}

We derive the first variation of the reduced objective in
\cref{eq:intro-optimization} and characterize stationary designs.
The constrained $L^2$ gradient flow then motivates the choice of
metric and the feasible descent direction in \cref{sec:discrete}.

\subsection{Reduced energy derivative and first-order optimality conditions}
\label{sec:reduced-optimality}

We use the notation of \cref{eq:intro-constitutive,eq:state-cont,eq:intro-energy-box}
and assume $c,\psi_0\in C^1([a,b])$ and $\ell\in\V^*$.
Uniform ellipticity and Korn's inequality ensure that
\cref{eq:state-cont} has a unique solution for each admissible design.
Eliminating the displacement gives the reduced problem
\begin{equation}
 \min_{\phi\in K_m}\E(\phi),\qquad
 K_m=\left\{v\in H^1(\Omega):\chi(v)\ge0\ \text{a.e.},\quad
                  \int_\Omega v\dd x=m_0\right\}.
 \label{eq:continuous-K}
\end{equation}

For a bounded feasible direction $v\in H^1(\Omega)$, differentiation
of \cref{eq:state-cont} along $\phi+tv$ at $t=0^+$ yields
\begin{equation}
 a_\phi(\mathbf u'(\phi)[v],\mathbf w)
 =-\int_\Omega c'(\phi)v\,\strain(\mathbf u):\Cmat_0:\strain(\mathbf w)\dd x
 \quad(\mathbf w\in\V),
 \label{eq:state-derivative-cont}
\end{equation}
where $\mathbf u=\mathbf u(\phi)$. Since the loads are fixed and
$a_\phi$ is symmetric, testing \cref{eq:state-derivative-cont}
with $\mathbf u$ gives
\begin{equation}
 \begin{aligned}
 C'(\phi)[v]&=\ell(\mathbf u'(\phi)[v])
 =a_\phi(\mathbf u'(\phi)[v],\mathbf u)
 =-\int_\Omega c'(\phi)vW_\phi\dd x,\\
 W_\phi&=\strain(\mathbf u):\Cmat_0:\strain(\mathbf u).
 \end{aligned}
 \label{eq:compliance-derivative-cont}
\end{equation}
Thus the current displacement suffices to evaluate the first variation
\begin{equation}
 \E'(\phi)[v]=\gamma\eps(\nabla\phi,\nabla v)
 +\frac{\gamma}{\eps}(\Psi_0'(\phi),v)
 -\int_\Omega c'(\phi)vW_\phi\dd x.
 \label{eq:reduced-derivative-cont}
\end{equation}
For every $v\in K_m$, the segment from $\phi$ to $v$ lies in $K_m$.
Differentiating along this segment at a local minimizer $\phi$ gives
the variational inequality
\begin{equation}
 \E'(\phi)[v-\phi]\ge0\qquad\text{for all }v\in K_m.
 \label{eq:continuous-stationary-VI}
\end{equation}

To express stationarity in terms of multipliers, write
$E_{\rm ph}=\E-C$ and introduce the Lagrangian
\begin{equation}
 \begin{aligned}
 \mathcal L(\phi,\mathbf u,\mathbf p,\lambda,\mu)
 ={}&E_{\rm ph}(\phi)+\ell(\mathbf u)+\ell(\mathbf p)
      -a_\phi(\mathbf u,\mathbf p)\\
 &+\lambda\left(\int_\Omega\phi\dd x-m_0\right)
      -\int_\Omega\mu\chi(\phi)\dd x.
 \end{aligned}
 \label{eq:full-lagrangian}
\end{equation}
Variation in $\mathbf p$ recovers \cref{eq:state-cont}.
Variation in $\mathbf u$ gives $a_\phi(\mathbf w,\mathbf p)=\ell(\mathbf w)$
for all $\mathbf w\in\V$, so $\mathbf p=\mathbf u$.
Under the regularity conditions discussed below, the phase component
of the Karush--Kuhn--Tucker (KKT) system reads
\begin{equation}
 -\gamma\eps\Delta\phi+\frac{\gamma}{\eps}\psi_0'(\phi)
 -c'(\phi)W_\phi+\lambda-\mu\chi'(\phi)=0
 \quad\text{in }\Omega,
 \label{eq:continuous-KKT-stationarity}
\end{equation}
with the natural boundary condition $\partial_n\phi=0$ and
\begin{equation}
 \int_\Omega\phi\dd x=m_0,\qquad
 \chi(\phi)\ge0,\quad \mu\ge0,\quad \mu\chi(\phi)=0
 \quad\text{a.e.}
 \label{eq:continuous-complementarity}
\end{equation}
The scalar $\lambda$ enforces the volume constraint. The single field
$\mu$ accounts for both bounds since $-\mu\chi'(\phi)$ equals
$-(b-a)\mu$ at $\phi=a$ and $(b-a)\mu$ at $\phi=b$.
Appendix~\ref{sec:continuum-normal} proves this representation
for normals in $L^2(\Omega)$.

\begin{remark}[Continuum regularity]
\label{rem:continuum-regularity}
The weak condition \cref{eq:continuous-stationary-VI} is meaningful
for $\mathbf u\in H^1$, since $W_\phi\in L^1$ and feasible differences
are bounded. An $L^2$ representation of the derivative requires
additional regularity. Sufficient conditions include
$\strain(\mathbf u)\in L^4$, $\Delta\phi\in L^2$, and a homogeneous
Neumann condition in the weak sense. The discrete KKT analysis
does not require these assumptions.
\end{remark}

\subsection{Constrained \texorpdfstring{$L^2$}{L2} gradient flow and energy dissipation}
\label{sec:constrained-flow}

For an artificial time step $\tau>0$, consider the minimizing movement
\begin{equation}
 \phi^{k+1}\in\argmin_{v\in K_m}
 \left\{\E(v)+\frac{\eps}{2\tau}\norm{v-\phi^k}_{L^2}^2\right\}.
 \label{eq:minimizing-movement}
\end{equation}
Applying the same one-sided variation as in
\cref{eq:continuous-stationary-VI} and formally passing to the
continuous-time limit gives
\begin{equation}
 \eps(\partial_t\phi,v-\phi)+\E'(\phi)[v-\phi]\ge0
 \quad(v\in K_m),\qquad \phi(t)\in K_m.
 \label{eq:flow-VI}
\end{equation}
The factor $\eps$ sets the artificial time scale. Stationary
solutions satisfy \cref{eq:continuous-stationary-VI}.

For the normal-cone formulation, introduce the closed convex set
\[
 \mathcal C_m=\left\{v\in L^2(\Omega):\chi(v)\ge0\ \text{a.e.},\quad
                 \int_\Omega v\dd x=m_0\right\},
 \qquad K_m=H^1(\Omega)\cap\mathcal C_m.
\]
The set $K_m$ is dense in $\mathcal C_m$ in $L^2$. Indeed, one can
clip smooth approximations to $[a,b]$ and restore the prescribed
integral by mixing with the constant $a$ or $b$. The mixing weight
tends to zero because $a|\Omega|<m_0<b|\Omega|$.
When $\E'$ has an $L^2$ representative, \cref{eq:flow-VI} therefore
takes the form
\[
 \eps\partial_t\phi+\nabla_{L^2}\E(\phi)+\xi=0,\qquad
 \xi\in N_{\mathcal C_m}(\phi),
\]
where $(\xi,v-\phi)\le0$ for every $v\in\mathcal C_m$.
By Appendix~\ref{sec:continuum-normal}, $\xi=\lambda-\mu\chi'(\phi)$
with the complementarity conditions in \cref{eq:continuous-complementarity}.

\begin{proposition}[Continuous dissipation]
Let $\phi$ be a feasible solution of the inclusion above, absolutely
continuous in $L^2(\Omega)$. Assume that the chain rules for the energy
and the indicator of $\mathcal C_m$ hold along $\phi$. Then for almost every $t$,
\begin{equation}
 \frac{\dd}{\dd t}\E(\phi(t))=-\eps\norm{\partial_t\phi}_{L^2}^2,
 \qquad \frac{\dd}{\dd t}\int_\Omega\phi\dd x=0.
 \label{eq:continuous-energy-law}
\end{equation}
\end{proposition}
\begin{proof}
The indicator vanishes along the feasible trajectory, so its chain rule
gives $(\xi,\partial_t\phi)=0$. Taking the inner product of the inclusion
with $\partial_t\phi$ and applying the energy chain rule yields the first
identity. The second follows by differentiating the volume constraint.
\end{proof}

The implicit problem \cref{eq:minimizing-movement} couples the new
design to its equilibrium displacement. To construct a direction using
only the current state, we replace $\E(v)$ by its first-order expansion
at $\phi^k$ and retain the quadratic distance term. After mass lumping,
this gives the weighted projection in \cref{sec:discrete} with
$\alpha=\tau/\eps$. The projection preserves feasibility, but the
linearization alone does not control the change in compliance over a
finite step. \Cref{sec:remainder,sec:nonlinear} bound this change to
select a relaxation parameter that guarantees sufficient decrease of
the original discrete energy.

\section{Mass-lumped finite elements and feasible directions}
\label{sec:discrete}
\subsection{A fixed positive-quadrature discrete model}
Let $\mathcal T_h$ be a regular conforming simplicial mesh of $\Omega$, 
we define the continuous piecewise linear finite element spaces for displacement $V_h$ and phase function $S_h$ respectively,
\begin{eqnarray*}
      V_h &=&\{{\mathbf v}_h\in [C^0(\bar{\Omega})]^d:{\mathbf v}_h|_T\in[P_1(T)]^d, \forall T\in{\mathcal T}_h,{\mathbf v}_h=0\ on\ \Gamma_D\},\\
      S_h &=& \{\eta_h\in C^0(\bar{\Omega}):\eta_h|_T\in P_1(T),\forall T\in{\mathcal T}_h\}.
\end{eqnarray*}
Denote the scalar nodal basis functions $\{\varphi_j\}_{j=1}^{N_\phi}$  and vector basis functions $\{\mathbf \psi_i\}_{i=1}^{N_u}$, where $N_\phi=\dim S_h, N_u=\dim V_h$.
Then the discrete displacement and phasefield can be represented as 
\begin{eqnarray}
      {\mathbf u}_h(x) &=&\sum_{i=1}^{N_u}U_i\psi_i(x), \ U_j\in\mathbf{R},\label{eq:FEMu}\\
      \phi_h(x) &=&\sum_{j=1}^{N_\phi}X_j\varphi_j,\ X_j\in\mathbf{R}. \label{eq:FEMphi}
\end{eqnarray}
Substitute \eqref{eq:FEMu} \eqref{eq:FEMphi} into the weak form~\eqref{eq:state-cont} and choose the test function $\mathbf{v}_h=\psi_j$, we get 
\begin{equation*}
      \mathbf{A(X)U}=F,\ {\mathbf A(X)}\in {\mathbf R}^{N_u\times N_u},\ {\mathbf U,F}\in{\mathbf R}^{N_u},\ {\mathbf X}\in{\mathbf R}^{N_\phi}.
\end{equation*}
Here the elements of stiffness matrix are
\[A_{ij}(\mathbf{X})=\displaystyle{\int_\Omega c(\phi_h)\Cmat_0{\mathcal E}(\psi_j):{\mathcal E}(\psi_i)}dx.\]
Choose a fixed positive elasticity quadrature with points $\mathbf{x}_q$ lying
in their associated elements and weights $\omega_q>0$. So ${\mathbf X}_q=\phi_h(x_q)$. Let $\mathbf G$ be the strain-displacement matrix. 

In 2d case, using the engineering shear strain convention
\begin{equation*}
      Voigt(\mathcal{E}(\mathbf{u}))=\left(
            \begin{array}{c}
                  \mathcal{E}_{11}(\mathbf{u})\\
                  \mathcal{E}_{22}(\mathbf u)\\
                  2\mathcal{E}_{12}(\mathbf u))
            \end{array}
      \right)=\left(
                        \begin{array}{c}
                              \partial_xu_1\\
                              \partial_yu_2\\
                              \partial_yu_1+\partial_xu_2              
                        \end{array}
                  \right),
\end{equation*}
for each vector basis function $\psi_j=(\psi_{j,1},\psi_{j,2})^T$, we can define its strain column vector as 
\begin{equation*}
      {\mathbf g}_j(x)=\left(
            \begin{array}{c}
                  \partial_x\psi_{j,1}(x)\\
                  \partial_y\psi_{j,2}(x)\\
                  \partial_y\psi_{j,1}(x)+\partial_x\psi_{j,2}(x)
            \end{array}
      \right)\in{\mathbf R}^3.
\end{equation*}
At the integration point $x_q$, we define $G_q=(\mathbf{g}_1(x_q),\ldots,\mathbf{g}_{N_u}(x_q))\in\mathbf{R}^{3\times N_u}$. So $Voigt\left(\mathcal{E} (U_i\psi_i)(x_q)\right) = G_q\mathbf{U}$,
and
\begin{equation*}
      {\mathbf A}_{ij}(\mathbf{X})=\sum_q\omega_qc(\phi_h(x_q))G^T_{q,i}\mathbf{C}_0G_{q,j},
\end{equation*}
where $G_{q,i}$ is the i-th column of matrix ${\mathbf G}_q$.
Assume the two-dimensional linear elastic material adopts an isotropic constirutive relation, and the reference elasticity matrix in the above engineering shear strain coordinates is
\begin{equation}
      \mathbf{C}_0=\left(\begin{array}{ccc}
            \lambda_1+2\mu_0 & \lambda_0 & 0 \\
            \lambda_0 & \lambda_0+2\mu_0 & 0 \\
            0 & 0 & \mu_0
      \end{array}\right),
\end{equation}
where $\lambda_0,\mu_0$ are Lam\'{e} constants. They can be represented by Yang's modulus $E_0$ and Poisson's ratio $\nu_0$ as
\[\lambda_0=\dfrac{E_0\nu_0}{(1+\nu_0)(1-2\nu_0)},\qquad \mu_0=\dfrac{E_0}{2(1+\nu_0)}\]
Define $D_q(\mathbf{X})=\omega_q c(\phi_h(x_q))\Cmat_0\in\mathbf{R}^{3\times 3}$, and let $\mathbf{D(X)}=\diag_q\{D_1(\mathbf{X}), D_2(\mathbf{X}),\ldots, D_{N_q}(\mathbf{X})\}\in\mathbf{R}^{3N_q\times 3N_q}$
Assembling all the nodes and integration points together yields
\begin{equation}
 \mathbf{A}(\mathbf{X})=\mathbf{G}^T\mathbf{D}(\mathbf{X})\mathbf{G},
 \label{eq:matrix-state}
\end{equation}
where $\mathbf{G}=(G_1^T,G_2^T,\ldots,G_{N_q}^T)^T\in\mathbf{R}^{3N_q\times N_u}$.

For phasefield function, using the mass lumping FEM, we define the mass matrix and stiffness matrix as
\begin{equation}
 \mathbf{M}=\diag(m_i),\quad m_i=\int_\Omega \varphi_i\dd x>0,\quad
 K_{ij}=(\nabla \varphi_i,\nabla \varphi_j),\quad \mathbf{w}=\mathbf{M}\one .
 \label{eq:mass-stiffness}
\end{equation}
and $\norm{\mathbf{X}}_{\mathbf{M}}^2=\mathbf{X}^T\mathbf{M}\mathbf{X}$.
The admissible nodal set is
\begin{equation}
 \Kset_h=\{\mathbf{X}\in\R^N:\chi(X_i)\ge0\ (1\le i\le N),
                    \quad \mathbf{w}^T\mathbf{X}=m_0\}.
 \label{eq:discrete-K}
\end{equation}
The identity $\mathbf{w}^T\mathbf{X}=\int_\Omega\phi_hdx$ is exact.
 Since $\chi(s)\ge0$ if and only if $s\in[a,b]$.
 For a simplicial $P_1$ phase field, the nodal constraint implies
 $\chi(\phi_h(x))\ge0$ throughout each element.
Its original reduced energy is
\begin{equation}
 \begin{split}
 \E_h(\mathbf{X})&=C_h(\mathbf{X})+E_{{\rm ph},h}(\mathbf{X}),\qquad
 C_h(\mathbf{X})=\mathbf{F}^T\mathbf{A}(\mathbf{X})^{-1}\mathbf{F},\\
 E_{{\rm ph},h}(\mathbf{X})&=
 \frac{\gamma\eps}{2}\mathbf{X}^T\mathbf{K}\mathbf{X}+
 \frac{\gamma}{\eps}\sum_i m_i\psi_0(X_i).
 \end{split}
 \label{eq:discrete-energy}
\end{equation}
All bounds use this same quadrature and energy. In the obstacle case,
$\E_h$ is the finite smooth part on $\Kset_h$.
With $\mathbf{p}(\mathbf{X})=\nabla\E_h(\mathbf{X})$, $\mathbf{g}(\mathbf{X})=\mathbf{M}^{-1}\mathbf{p}(\mathbf{X})$, and
$\mathbf{A}_i'(\mathbf{X})=\partial \mathbf{A}(\mathbf{X})/\partial X_i$, one state solve gives
\begin{equation}
 p_i(\mathbf{X})=-\mathbf{U}^T\mathbf{A}_i'(\mathbf{X})\mathbf{U}+\gamma\eps(\mathbf{K}\mathbf{X})_i+
             \frac{\gamma}{\eps}m_i\psi_0'(X_i).
 \label{eq:gradient-discrete}
\end{equation}
No finite differencing of the reduced objective is required.

For the nonlinear scalar constraint function $\chi$, the discrete
Lagrangian uses one weighted nodal multiplier $\boldsymbol\mu\ge0$:
\[
 L_h(\mathbf{X},\lambda,\boldsymbol\mu)
 =\E_h(\mathbf{X})+\lambda(\mathbf{w}^T\mathbf{X}-m_0)
 -\sum_{i=1}^N m_i\mu_i\chi(X_i).
\]
Because 
\[
\dfrac{\partial L_h}{\partial X_i} = \dfrac{\partial E_h}{\partial X_i}+\lambda m_i-m_i\mu_i\chi'(X_i),
\]
and $p_i(X)=m_i g_i(X)$.
The KKT conditions are, componentwise,
\begin{equation}
 \begin{gathered}
 g_i(\mathbf{X})+\lambda -\mu_i\chi'(X_i)=0\quad (1\le i\le N),
 \qquad \mathbf{X}\in\Kset_h,\\
 \chi(X_i)\ge0,\quad \mu_i\ge0,\quad
 \mu_i\chi(X_i)=0\quad(1\le i\le N).
 \end{gathered}
 \label{eq:discrete-KKT}
\end{equation}
Which equivalent to the variational inequality
\begin{equation}
 \mathbf{p}(\mathbf{X})^T(\mathbf{V}-\mathbf{X})\ge0\qquad(\mathbf{V}\in\Kset_h).
 \label{eq:stationary-VI}
\end{equation}
The variational inequality \eqref{eq:stationary-VI} provides a multiplier-free characterization of the discrete KKT conditions. However, solving this nonlinear variational inequality directly is computationally challenging, since the reduced gradient $\mathbf{p}(\mathbf{X})$ depends nonlinearly on the design variables through the elastic equilibrium equation. Instead, we adopt a projected-gradient approach: at each feasible design, the reduced gradient is evaluated and used to construct a weighted projection onto the admissible set. This projection amounts to a strictly convex quadratic minimization problem and yields a feasible descent direction whenever the current design is not stationary. Moreover, the vanishing of the projected direction is equivalent to the discrete KKT conditions, providing a natural stationarity criterion. In the following subsection, we establish these properties and derive an efficient implementation of the weighted projection. The resulting descent direction will subsequently be combined with an explicit step-size strategy to guarantee dissipation of the original discrete reduced energy.

The feasible descent direction is constructed within the
projected-gradient framework, closely related to the
variable-metric projection method of Blank and Rupprecht
\cite{BlankRupprecht2017}. In the present work, we employ
a diagonal lumped-mass metric, which reduces the projection
onto the box-and-volume constrained set to a scalar
multiplier equation. 

The main distinction of the present
method lies in replacing the Armijo line search used in
\cite{BlankRupprecht2017} by an explicit, computable
sufficient-decrease certificate based on directional bounds
for the reduced elastic compliance. For fixed loads,
the step size can consequently be determined without
solving the elasticity equation at trial designs,
while preserving feasibility and guaranteeing dissipation
of the original discrete energy.
\subsection{Weighted projection and its finite implementation}

Motivated by the minimizing-movement formulation
\eqref{eq:minimizing-movement}, we construct a feasible
descent direction by replacing the discrete reduced energy
with its first-order approximation at the current feasible
design $\mathbf{X}\in\Kset_h$, while retaining the quadratic
distance term in the mass-lumped $L^2$ metric.

More precisely, for a given parameter $\alpha>0$, we consider
the quadratic minimization problem
\begin{equation}
\label{eq:linearized-minimization}
\mathbf{Z}
=\argmin_{\mathbf{V}\in\Kset_h}
\left\{
\mathbf{p}(\mathbf{X})^T
(\mathbf{V}-\mathbf{X})
+\frac{1}{2\alpha}
\|\mathbf{V}-\mathbf{X}\|_{\mathbf{M}}^2
\right\}.
\end{equation}
The choice $\alpha=\tau/\eps$ establishes the connection
with the constrained $L^2$ gradient flow.

Recall that
$\mathbf{g}(\mathbf{X})
=\mathbf{M}^{-1}\mathbf{p}(\mathbf{X})$
is the gradient of the discrete reduced energy with respect
to the mass-lumped inner product.
Completing the square gives
\begin{equation*}
\begin{aligned}
&\mathbf{p}(\mathbf{X})^T
(\mathbf{V}-\mathbf{X})
+\frac{1}{2\alpha}
\|\mathbf{V}-\mathbf{X}\|_{\mathbf{M}}^2
\\
&\quad=
\frac{1}{2\alpha}
\left\|
\mathbf{V}-
\left(\mathbf{X}
-\alpha\mathbf{g}(\mathbf{X})\right)
\right\|_{\mathbf{M}}^2
-\frac{\alpha}{2}
\|\mathbf{g}(\mathbf{X})\|_{\mathbf{M}}^2.
\end{aligned}
\end{equation*}
Since the last term is independent of $\mathbf{V}$,
the minimization problem
\eqref{eq:linearized-minimization}
is equivalent to a weighted projection onto the
discrete admissible set. We therefore define
\begin{equation}
\label{eq:projection}
\begin{aligned}
\mathbf{Y}
&=\mathbf{X}-\alpha\mathbf{g}(\mathbf{X}),\\
\mathbf{Z}
&=P_{\Kset_h}^{\mathbf{M}}(\mathbf{Y})
:=\argmin_{\mathbf{V}\in\Kset_h}
\frac12\|\mathbf{V}-\mathbf{Y}\|_{\mathbf{M}}^2,\\
\mathbf{d}
&=\mathbf{Z}-\mathbf{X}.
\end{aligned}
\end{equation}

The resulting direction is feasible and can be computed
using only the reduced gradient at the current design.
The following lemma establishes its descent property
and characterizes the discrete stationary points.
\begin{lemma}[Projection, descent, and stationarity]
\label{lem:projection}
The projection exists and is unique. With $s=-\mathbf{p}(\mathbf{X})^T\mathbf{d}$,
\begin{equation}
 s\ge\alpha^{-1}\norm{\mathbf{d}}_{\mathbf{M}}^2.
 \label{eq:descent-direction}
\end{equation}
Moreover, $\mathbf{d}=\mathbf{0}$ if and only if \cref{eq:stationary-VI} holds.
\end{lemma}

\begin{proof}
Since $\Kset_h$ is a nonempty, closed, and bounded
convex subset of $\mathbb{R}^N$, and $\mathbf{M}$
is symmetric positive definite, the functional
\[
J(\mathbf{V})
=\frac12\|\mathbf{V}-\mathbf{Y}\|_{\mathbf{M}}^2
\]
is continuous and strictly convex. Consequently,
the weighted projection problem
\eqref{eq:projection} admits a unique minimizer
$\mathbf{Z}\in\Kset_h$.

We first establish the descent estimate.
By the first-order optimality condition for the
convex projection problem,
\[
\bigl[\mathbf{M}(\mathbf{Z}-\mathbf{Y})\bigr]^T
(\mathbf{V}-\mathbf{Z})\ge0,
\qquad \forall\,\mathbf{V}\in\Kset_h.
\]
Recalling that
\[
\mathbf{Y}
=\mathbf{X}-\alpha\mathbf{M}^{-1}
\mathbf{p}(\mathbf{X}),
\qquad
\mathbf{d}=\mathbf{Z}-\mathbf{X},
\]
we obtain
\[
\bigl(\mathbf{M}\mathbf{d}
+\alpha\mathbf{p}(\mathbf{X})\bigr)^T
(\mathbf{V}-\mathbf{Z})\ge0,
\qquad \forall\,\mathbf{V}\in\Kset_h.
\]
Since $\mathbf{X}\in\Kset_h$, choosing
$\mathbf{V}=\mathbf{X}$ yields
\[
-\|\mathbf{d}\|_{\mathbf{M}}^2
-\alpha\mathbf{p}(\mathbf{X})^T\mathbf{d}
\ge0.
\]
Therefore,
\[
s=-\mathbf{p}(\mathbf{X})^T\mathbf{d}
\ge\frac1\alpha
\|\mathbf{d}\|_{\mathbf{M}}^2,
\]
which proves \eqref{eq:descent-direction}.
In particular, $\mathbf{d}$ is a strict descent
direction for the original discrete reduced
energy whenever $\mathbf{d}\ne\mathbf{0}$.

It remains to establish the equivalence between
$\mathbf{d}=\mathbf{0}$ and the stationarity
condition \eqref{eq:stationary-VI}.
If $\mathbf{d}=\mathbf{0}$, then
$\mathbf{Z}=\mathbf{X}$, and the projection
optimality condition reduces to
\[
\alpha\mathbf{p}(\mathbf{X})^T
(\mathbf{V}-\mathbf{X})\ge0,
\qquad \forall\,\mathbf{V}\in\Kset_h.
\]
Since $\alpha>0$, this is precisely
\eqref{eq:stationary-VI}.

Conversely, suppose that $\mathbf{X}$ satisfies
\eqref{eq:stationary-VI}. For any
$\mathbf{V}\in\Kset_h$, expanding the projection
functional gives
\begin{align*}
J(\mathbf{V})-J(\mathbf{X})
&=\frac12\|\mathbf{V}-\mathbf{X}\|_{\mathbf{M}}^2
 +(\mathbf{X}-\mathbf{Y})^T\mathbf{M}
  (\mathbf{V}-\mathbf{X})\\
&=\frac12\|\mathbf{V}-\mathbf{X}\|_{\mathbf{M}}^2
 +\alpha\mathbf{p}(\mathbf{X})^T
  (\mathbf{V}-\mathbf{X})\\
&\ge\frac12\|\mathbf{V}-\mathbf{X}\|_{\mathbf{M}}^2
\ge0,
\end{align*}
where the first inequality follows from
\eqref{eq:stationary-VI}.
Since $\mathbf{M}$ is positive definite, the
inequality is strict whenever
$\mathbf{V}\ne\mathbf{X}$. Thus $\mathbf{X}$
is the unique minimizer of the weighted
projection problem. By uniqueness,
$\mathbf{Z}=\mathbf{X}$ and hence
$\mathbf{d}=\mathbf{0}$.
This completes the proof.
\end{proof}

\begin{proposition}[Finite box--mass projection]
\label{prop:projection-formula}
There is a scalar $\lambda$ such that
\begin{equation}
 Z_i=\clip_{[a,b]}(Y_i-\lambda),\qquad
 \sum_i m_i\clip_{[a,b]}(Y_i-\lambda)=m_0.
 \label{eq:clip}
\end{equation}
It is computable by a finite $O(N\log N)$ breakpoint sweep.
\end{proposition}

\begin{proof}
By Lemma~\ref{lem:projection}, the weighted projection
problem \eqref{eq:projection} admits a unique minimizer
$\mathbf{Z}\in\Kset_h$. Recall that
\[
\Kset_h
=
\left\{
\mathbf{V}\in\mathbb{R}^N:
\chi(V_i)\ge 0,\quad
\sum_{i=1}^N m_iV_i=m_0
\right\},
\]
where $\chi(s)=(s-a)(b-s)$ and $m_i>0$.
The projection problem can therefore be written as
\[
\min_{\mathbf{V}\in\Kset_h}
\frac12\sum_{i=1}^N m_i(V_i-Y_i)^2.
\]

The interior-mass assumption guarantees the
existence of a strictly feasible constant vector.
Hence the KKT conditions are
necessary and sufficient for optimality.
Introducing a scalar multiplier $\lambda$ for
the volume constraint and nonnegative nodal
multipliers $\mu_i$ for $\chi(V_i)\ge0$, we obtain
\begin{equation*}
\begin{aligned}
Z_i-Y_i+\lambda-\mu_i\chi'(Z_i)&=0,\\
\chi(Z_i)\ge0,\qquad \mu_i&\ge0,\\
\mu_i\chi(Z_i)&=0,
\end{aligned}
\qquad i=1,\ldots,N,
\end{equation*}
together with
$\sum_{i=1}^N m_iZ_i=m_0$.

We distinguish three cases. If $a<Z_i<b$,
then $\chi(Z_i)>0$, and complementarity implies
$\mu_i=0$. Consequently, $Z_i=Y_i-\lambda$.
If $Z_i=a$, using $\chi'(a)=b-a>0$ gives
\[
Y_i-\lambda=a-\mu_i(b-a)\le a.
\]
Similarly, if $Z_i=b$, then
$\chi'(b)=-(b-a)$, and hence
\[
Y_i-\lambda=b+\mu_i(b-a)\ge b.
\]
Combining these cases yields
\[
Z_i=\operatorname{clip}_{[a,b]}(Y_i-\lambda).
\]
Substitution into the volume constraint gives
the scalar equation in \eqref{eq:clip}.

To establish the existence of a multiplier
satisfying this equation, define
\[
H(\lambda)
=
\sum_{i=1}^N m_i
\operatorname{clip}_{[a,b]}(Y_i-\lambda).
\]
Since all $m_i$ are positive, $H$ is continuous,
nonincreasing, and piecewise affine. Moreover,
\[
\lim_{\lambda\to-\infty}H(\lambda)
=b\sum_{i=1}^Nm_i,
\qquad
\lim_{\lambda\to+\infty}H(\lambda)
=a\sum_{i=1}^Nm_i.
\]
The interior-mass condition
\[
a\sum_{i=1}^Nm_i
<m_0<
b\sum_{i=1}^Nm_i
\]
therefore guarantees, by continuity, the
existence of at least one $\lambda$ such that
$H(\lambda)=m_0$.

It remains to establish the finite
implementation and its complexity.
For each index $i$, the function
$\operatorname{clip}_{[a,b]}(Y_i-\lambda)$
changes its affine expression only at the
two breakpoints $Y_i-b$ and $Y_i-a$.
Consequently, sorting these at most $2N$
breakpoints partitions the real line into
intervals on which the active sets remain fixed.

On such an interval, let
\[
\begin{aligned}
I&=\{i:a<Y_i-\lambda<b\},\\
L&=\{i:Y_i-\lambda\le a\},\\
U&=\{i:Y_i-\lambda\ge b\}.
\end{aligned}
\]
The volume equation then reduces to
\[
\sum_{i\in I}m_i(Y_i-\lambda)
+a\sum_{i\in L}m_i
+b\sum_{i\in U}m_i=m_0.
\]
If $I\ne\varnothing$, the multiplier is
therefore given explicitly by
\begin{equation}
\lambda=
\frac{
\displaystyle
\sum_{i\in I}m_iY_i
+a\sum_{i\in L}m_i
+b\sum_{i\in U}m_i-m_0
}{
\displaystyle\sum_{i\in I}m_i
}.
\label{eq:projection-root}
\end{equation}
A candidate is accepted when it belongs
to the corresponding breakpoint interval.
If $I=\varnothing$, then $H$ is constant
on that interval. Whenever this constant
equals $m_0$, any multiplier in the interval
produces the same projection vector.
Roots occurring at breakpoints are handled
by continuity.

The breakpoints can be sorted in
$O(N\log N)$ operations. During a subsequent
linear sweep, the weighted sums associated
with $I$, $L$, and $U$ can be updated as
indices change their status. Processing
coincident breakpoints together ensures
that the entire sweep requires $O(N)$
additional operations. Thus the projection
can be computed in $O(N\log N)$ operations.

Finally, although the scalar multiplier
need not be unique when $H$ has a flat
segment at the prescribed mass, the
projection vector $\mathbf{Z}$ is unique
by the strict convexity of the objective.
This completes the proof.
\end{proof}
Proposition \ref{prop:projection-formula} provides an efficient implementation of the weighted projection step by reducing the box-and-volume constrained quadratic program to a scalar piecewise-affine equation. Consequently, the feasible descent direction can be computed without solving an additional global optimization problem.
\begin{remark}
 Although the weighted projection is a nonlinear, piecewise affine mapping, Proposition \ref{prop:projection-formula} shows that it can be evaluated by solving a scalar piecewise-affine equation through a finite breakpoint-sorting procedure. Thus, no additional global nonlinear system or general-purpose quadratic programming solver is required. The term *linear solves only* refers to the fact that all global equation systems arising in each outer iteration are linear, while the projection and the explicit step-size selection involve nonlinear algebraic operations.
\end{remark}

\section{Directional elastic remainders and an explicit sufficient step}
\label{sec:remainder}
The preceding section provides a feasible descent direction through a weighted projection, but this property alone does not guarantee a decrease in the original discrete energy for a finite step size. The purpose of this section is to construct an explicit, computable step-size criterion that ensures sufficient energy decrease without evaluating the elastic state at trial designs. We first derive an exact directional remainder identity for the reduced compliance under affine stiffness and load dependence, and establish an upper bound based on a relative stiffness estimate. For fixed external loads, we then develop a local, computable bound that depends only on the current displacement field and avoids additional sensitivity solves. Combining this bound with a directional estimate of the phase-field energy yields an explicit sufficient-decrease condition and a corresponding step-size formula. The resulting construction guarantees dissipation of the original discrete reduced energy while avoiding the repeated elasticity solves typically required by backtracking line searches. Extensions to nonlinear material interpolation laws are addressed in the next section.
\subsection{An exact identity for affine stiffness and loads}

The main algorithm uses fixed loads (i.e. function $f$ and $t$ are independent of $\phi$). The following identity is stated
slightly more generally to expose which parts extend to design-dependent
loads. Write $C_h(\mathbf{X})=\mathbf{F}(\mathbf{X})^T\mathbf{A}(\mathbf{X})^{-1}\mathbf{F}(\mathbf{X})$.

\begin{lemma}[Exact affine compliance remainder]
\label{lem:affine}
Suppose $\mathbf{A}$ and $\mathbf{F}$ are affine along $\mathbf{X}+\theta \mathbf{d}$. Set
\[
 \mathbf{A}=\mathbf{A}(\mathbf{X}),\quad \mathbf{F}=\mathbf{F}(\mathbf{X}),\quad \mathbf{U}=\mathbf{A}^{-1}\mathbf{F},\quad
 \mathbf{B}=\mathbf{A}'(\mathbf{X})[\mathbf{d}],\quad b_{\mathbf{F}}=\mathbf{F}'(\mathbf{X})[\mathbf{d}],\quad \mathbf{r}=b_{\mathbf{F}}-\mathbf{B}\mathbf{U} .
\]
Whenever $\mathbf{A}_\theta=\mathbf{A}+\theta \mathbf{B}$ is positive definite,
\begin{equation}
 \begin{split}
 C_h(\mathbf{X}+\theta \mathbf{d})
 &= C_h(\mathbf{X})+\theta C_h'(\mathbf{X})[\mathbf{d}]
                  +\theta^2 \mathbf{r}^T\mathbf{A}_\theta^{-1}\mathbf{r},\\
 C_h'(\mathbf{X})[\mathbf{d}]&=2b_{\mathbf{F}}^TU-\mathbf{U}^T\mathbf{B}\mathbf{U} .
 \end{split}
 \label{eq:exact-affine}
\end{equation}
If $\mathbf{A}\mathbf{W}=\mathbf{r}$ and $\mu=\mathbf{r}^TW$, then
\begin{equation}
 \mu=\mathbf{W}^T\mathbf{A}\mathbf{W}\ge0,\qquad \mathbf{W}=\mathbf{U}'(\mathbf{X})[\mathbf{d}],\qquad
 C_h''(\mathbf{X})[\mathbf{d},\mathbf{d}]=2\mu .
 \label{eq:mu}
\end{equation}
\end{lemma}

\begin{proof}
By the affine dependence of $\mathbf{A}$ and
$\mathbf{F}$ along the direction $\mathbf{d}$,
we have
\[
\mathbf{A}(\mathbf{X}+\theta\mathbf{d})
=\mathbf{A}_{\theta}
=\mathbf{A}+\theta\mathbf{B},
\]
and
\[
\mathbf{F}(\mathbf{X}+\theta\mathbf{d})
=\mathbf{F}+\theta b_{\mathbf{F}}.
\]
Since $\mathbf{A}\mathbf{U}=\mathbf{F}$ and
$\mathbf{r}=b_{\mathbf{F}}-\mathbf{B}\mathbf{U}$,
it follows that
\begin{align*}
\mathbf{F}+\theta b_{\mathbf{F}}
&=\mathbf{A}\mathbf{U}
  +\theta b_{\mathbf{F}}\\
&=(\mathbf{A}+\theta\mathbf{B})\mathbf{U}
  +\theta(b_{\mathbf{F}}-\mathbf{B}\mathbf{U})\\
&=\mathbf{A}_{\theta}\mathbf{U}
  +\theta\mathbf{r}.
\end{align*}
Consequently, using the symmetry and positive
definiteness of $\mathbf{A}_{\theta}$, we obtain
\begin{align*}
&C_h(\mathbf{X}+\theta\mathbf{d})\\
&=(\mathbf{F}+\theta b_{\mathbf{F}})^T
  \mathbf{A}_{\theta}^{-1}
  (\mathbf{F}+\theta b_{\mathbf{F}})\\
&=(\mathbf{A}_{\theta}\mathbf{U}
  +\theta\mathbf{r})^T
  \mathbf{A}_{\theta}^{-1}
  (\mathbf{A}_{\theta}\mathbf{U}
  +\theta\mathbf{r})\\
&=\mathbf{U}^T\mathbf{A}_{\theta}\mathbf{U}
  +2\theta\mathbf{U}^T\mathbf{r}
  +\theta^2\mathbf{r}^T
   \mathbf{A}_{\theta}^{-1}\mathbf{r}\\
&=\mathbf{U}^T\mathbf{A}\mathbf{U}
  +\theta\left(
     \mathbf{U}^T\mathbf{B}\mathbf{U}
     +2\mathbf{U}^T\mathbf{r}
   \right)
  +\theta^2\mathbf{r}^T
   \mathbf{A}_{\theta}^{-1}\mathbf{r}.
\end{align*}
Since
\[
\mathbf{U}^T\mathbf{A}\mathbf{U}
=\mathbf{F}^T\mathbf{A}^{-1}\mathbf{F}
=C_h(\mathbf{X}),
\]
and
\begin{align*}
\mathbf{U}^T\mathbf{B}\mathbf{U}
+2\mathbf{U}^T\mathbf{r}
&=\mathbf{U}^T\mathbf{B}\mathbf{U}
+2\mathbf{U}^T
 (b_{\mathbf{F}}-\mathbf{B}\mathbf{U})\\
&=2b_{\mathbf{F}}^T\mathbf{U}
-\mathbf{U}^T\mathbf{B}\mathbf{U},
\end{align*}
we conclude that
\[
C_h(\mathbf{X}+\theta\mathbf{d})
=C_h(\mathbf{X})
+\theta C_h'(\mathbf{X})[\mathbf{d}]
+\theta^2\mathbf{r}^T
 \mathbf{A}_{\theta}^{-1}\mathbf{r},
\]
where
\[
C_h'(\mathbf{X})[\mathbf{d}]
=2b_{\mathbf{F}}^T\mathbf{U}
-\mathbf{U}^T\mathbf{B}\mathbf{U}.
\]
This establishes \eqref{eq:exact-affine}.

Next, differentiating the state equation
\[
\mathbf{A}(\mathbf{X})\mathbf{U}(\mathbf{X})
=\mathbf{F}(\mathbf{X})
\]
in the direction $\mathbf{d}$ gives
\[
\mathbf{B}\mathbf{U}
+\mathbf{A}\mathbf{U}'(\mathbf{X})[\mathbf{d}]
=b_{\mathbf{F}}.
\]
Thus,
\[
\mathbf{A}\mathbf{U}'(\mathbf{X})[\mathbf{d}]
=b_{\mathbf{F}}-\mathbf{B}\mathbf{U}
=\mathbf{r}.
\]
Since $\mathbf{A}$ is positive definite, the
solution of $\mathbf{A}\mathbf{W}=\mathbf{r}$
is unique, and hence
\[
\mathbf{W}
=\mathbf{U}'(\mathbf{X})[\mathbf{d}]
=\mathbf{A}^{-1}\mathbf{r}.
\]
It follows that
\[
\mu=\mathbf{r}^T\mathbf{W}
=\mathbf{W}^T\mathbf{A}\mathbf{W}
\ge0.
\]

Finally, since
$\mathbf{A}_{\theta}^{-1}\to\mathbf{A}^{-1}$
as $\theta\to0$, the exact remainder
identity implies
\[
\lim_{\theta\to0}
\frac{
C_h(\mathbf{X}+\theta\mathbf{d})
-C_h(\mathbf{X})
-\theta C_h'(\mathbf{X})[\mathbf{d}]
}{\theta^2}
=\mathbf{r}^T\mathbf{A}^{-1}\mathbf{r}
=\mu.
\]
Comparing this limit with the second-order
Taylor expansion of the reduced compliance,
we obtain
\[
C_h''(\mathbf{X})[\mathbf{d},\mathbf{d}]
=2\mu.
\]
This proves \eqref{eq:mu} and completes the proof.
\end{proof}

\begin{lemma}[Relative stiffness certificate]
\label{lem:relative}
If a computable $\rho\ge0$ satisfies $\mathbf{B}\succeq-\rho \mathbf{A}$, then
\begin{equation}
 \mathbf{r}^T(\mathbf{A}+\theta \mathbf{B})^{-1}\mathbf{r}
       \le\frac{\mu}{1-\rho\theta}
       \qquad(0\le\theta,\ \rho\theta<1).
 \label{eq:relative-remainder}
\end{equation}
For scalar interpolation and positive quadrature, one may take
\begin{equation}
 h_q=c'(X_q)d_q,\qquad
 \rho=\max_q\left[-\frac{h_q}{c(X_q)}\right]_+ .
 \label{eq:rho}
\end{equation}
If $c$ is affine and $\mathbf{Z}=\mathbf{X}+\mathbf{d}\in\Kset_h$, then
$\rho\le1-c_*/c^*<1$, so the whole segment $0\le\theta\le1$
has a positive denominator.
\end{lemma}

\begin{proof}
We first establish the bound for the inverse
stiffness matrix. Since
\[
\mathbf{B}\succeq-\rho\mathbf{A},
\]
for any $\theta\ge0$ we have
\[
\mathbf{A}_{\theta}
=\mathbf{A}+\theta\mathbf{B}
\succeq(1-\rho\theta)\mathbf{A}.
\]
Under the condition $\rho\theta<1$,
the positive definiteness of $\mathbf{A}$
implies
\[
\mathbf{A}_{\theta}
\succeq(1-\rho\theta)\mathbf{A}
\succ0.
\]
Since matrix inversion reverses the
Loewner order on symmetric positive
definite matrices, it follows that
\[
\mathbf{A}_{\theta}^{-1}
\preceq
\frac{1}{1-\rho\theta}\mathbf{A}^{-1}.
\]
Consequently,
\[
\begin{aligned}
\mathbf{r}^T\mathbf{A}_{\theta}^{-1}\mathbf{r}
&\le
\frac{1}{1-\rho\theta}
\mathbf{r}^T\mathbf{A}^{-1}\mathbf{r}\\
&=
\frac{\mu}{1-\rho\theta},
\end{aligned}
\]
which proves \eqref{eq:relative-remainder}.

We next show that the proposed choice of
$\rho$ satisfies the required matrix
inequality. Recall from
\eqref{eq:matrix-state} that
\[
\mathbf{A}
=\mathbf{G}^T\mathbf{D}(\mathbf{X})\mathbf{G},
\qquad
\mathbf{D}(\mathbf{X})
=\operatorname{diag}_q
\{\omega_q c(X_q)\Cmat_0\}.
\]
For scalar material interpolation,
the directional derivative of the
stiffness matrix is
\[
\mathbf{B}
=\mathbf{A}'(\mathbf{X})[\mathbf{d}]
=\mathbf{G}^T
\mathbf{D}'(\mathbf{X})[\mathbf{d}]
\mathbf{G},
\]
where
\[
\mathbf{D}'(\mathbf{X})[\mathbf{d}]
=\operatorname{diag}_q
\{\omega_q h_q\Cmat_0\},
\qquad
h_q=c'(X_q)d_q.
\]
Choose
\[
\rho=
\max_q\left[-\frac{h_q}{c(X_q)}\right]_+.
\]
Since $c(X_q)>0$, this definition
implies
\[
h_q+\rho c(X_q)\ge0
\qquad\text{for every }q.
\]
Using the positivity of the quadrature
weights and the positive definiteness
of $\Cmat_0$, we obtain
\[
\begin{aligned}
&\mathbf{D}'(\mathbf{X})[\mathbf{d}]
+\rho\mathbf{D}(\mathbf{X})\\
&\quad=
\operatorname{diag}_q
\left\{
\omega_q
\bigl(h_q+\rho c(X_q)\bigr)\Cmat_0
\right\}
\succeq0.
\end{aligned}
\]
Therefore,
\[
\begin{aligned}
\mathbf{B}+\rho\mathbf{A}
&=
\mathbf{G}^T
\left(
\mathbf{D}'(\mathbf{X})[\mathbf{d}]
+\rho\mathbf{D}(\mathbf{X})
\right)\mathbf{G}\\
&\succeq0,
\end{aligned}
\]
which establishes
$\mathbf{B}\succeq-\rho\mathbf{A}$.

Finally, suppose that $c$ is affine
and $\mathbf{Z}=\mathbf{X}+\mathbf{d}
\in\Kset_h$. Since
\[
c(Z_q)=c(X_q)+c'(X_q)d_q
=c(X_q)+h_q,
\]
and both $\mathbf{X}$ and $\mathbf{Z}$
are feasible, the uniform material
bounds give
\[
c_*\le c(X_q),c(Z_q)\le c^*.
\]
It follows that
\[
\begin{aligned}
-\frac{h_q}{c(X_q)}
&=1-\frac{c(Z_q)}{c(X_q)}\\
&\le 1-\frac{c_*}{c(X_q)}\\
&\le 1-\frac{c_*}{c^*}.
\end{aligned}
\]
Taking positive parts and maximizing
over the quadrature points yields
\[
0\le\rho\le1-\frac{c_*}{c^*}<1.
\]
Hence $1-\rho\theta>0$ for every
$\theta\in[0,1]$, and
\eqref{eq:relative-remainder} holds
throughout the entire feasible segment.
This completes the proof.
\end{proof}

\subsection{A local certificate requiring no sensitivity solve}
\label{subsec:beta}
For fixed loads, let $\mathbf{A}=\mathbf{G}^TDG$ as in \cref{eq:matrix-state}, and put
\begin{equation}
 \boldsymbol{\tau}_0=-\mathbf{D}'(\mathbf{X})[\mathbf{d}]\mathbf{G}\mathbf{U},\qquad
 \mathbf{r}=\mathbf{G}^T\boldsymbol{\tau}_0=-\mathbf{B}\mathbf{U},\qquad
 \beta=\boldsymbol{\tau}_0^T\mathbf{D}^{-1}\boldsymbol{\tau}_0 .
 \label{eq:beta-matrix}
\end{equation}
The quadrature stress vector $\boldsymbol{\tau}_0$ includes the quadrature weights
through $\mathbf{D}$. All inverses in \cref{eq:beta-matrix} are small local
constitutive-block inverses.

\begin{proposition}[Local upper bound and exact conservativeness gap]
\label{prop:beta}
The sensitivity coefficient satisfies
\begin{equation}
 \begin{split}
 \mu
 &=\min_{\mathbf{G}^T\boldsymbol{\tau}=\mathbf{r}}\boldsymbol{\tau}^T\mathbf{D}^{-1}\boldsymbol{\tau}\le\beta,\\
 \beta-\mu
 &=\norm{\boldsymbol{\tau}_0-\mathbf{D}\mathbf{G}\mathbf{W}}_{\mathbf{D}^{-1}}^2 .
 \end{split}
 \label{eq:beta-gap}
\end{equation}
For $\Cmat(s)=c(s)\Cmat_0$,
\begin{equation}
 \beta=\sum_q\omega_q
     \frac{[c'(X_q)d_q]^2}{c(X_q)}\,W_q,\qquad
 W_q=\strain_q(\mathbf{U}):\Cmat_0:\strain_q(\mathbf{U}).
 \label{eq:beta-local}
\end{equation}
Thus $\beta$ requires only the current displacement and local arithmetic.
\end{proposition}

\begin{proof}
Recall that
\[
\mathbf{A}=\mathbf{G}^T\mathbf{D}\mathbf{G},
\qquad
\mathbf{A}\mathbf{W}=\mathbf{r},
\]
where $\mathbf{D}$ is symmetric positive definite.
Since $\mathbf{A}$ is positive definite,
$\mathbf{W}=\mathbf{A}^{-1}\mathbf{r}$
is uniquely determined, and
\[
\mu=\mathbf{r}^T\mathbf{W}
=\mathbf{W}^T\mathbf{A}\mathbf{W}.
\]

We first establish the minimum characterization
of $\mu$. Define
\[
\boldsymbol{\tau}_*
=\mathbf{D}\mathbf{G}\mathbf{W}.
\]
Then
\[
\mathbf{G}^T\boldsymbol{\tau}_*
=\mathbf{G}^T\mathbf{D}\mathbf{G}\mathbf{W}
=\mathbf{A}\mathbf{W}
=\mathbf{r},
\]
so that $\boldsymbol{\tau}_*$ is admissible
for the constrained minimization problem
in \eqref{eq:beta-gap}.

Let $\boldsymbol{\tau}$ be any vector satisfying
$\mathbf{G}^T\boldsymbol{\tau}=\mathbf{r}$,
and set
\[
\boldsymbol{\delta}
=\boldsymbol{\tau}-\boldsymbol{\tau}_*.
\]
By the admissibility of both
$\boldsymbol{\tau}$ and $\boldsymbol{\tau}_*$,
we have
\[
\mathbf{G}^T\boldsymbol{\delta}
=\mathbf{0}.
\]
Expanding the quadratic form gives
\begin{align*}
\boldsymbol{\tau}^T\mathbf{D}^{-1}
\boldsymbol{\tau}
&=
(\boldsymbol{\tau}_*+\boldsymbol{\delta})^T
\mathbf{D}^{-1}
(\boldsymbol{\tau}_*+\boldsymbol{\delta})\\
&=
\boldsymbol{\tau}_*^T\mathbf{D}^{-1}
\boldsymbol{\tau}_*
+2\boldsymbol{\tau}_*^T\mathbf{D}^{-1}
\boldsymbol{\delta}
+\boldsymbol{\delta}^T\mathbf{D}^{-1}
\boldsymbol{\delta}.
\end{align*}
The cross term vanishes because
\[
\boldsymbol{\tau}_*^T\mathbf{D}^{-1}
\boldsymbol{\delta}
=
\mathbf{W}^T\mathbf{G}^T
\boldsymbol{\delta}=0.
\]
Furthermore,
\[
\boldsymbol{\tau}_*^T\mathbf{D}^{-1}
\boldsymbol{\tau}_*
=
\mathbf{W}^T\mathbf{G}^T\mathbf{D}
\mathbf{G}\mathbf{W}
=
\mathbf{W}^T\mathbf{A}\mathbf{W}
=\mu.
\]
Consequently,
\[
\boldsymbol{\tau}^T\mathbf{D}^{-1}
\boldsymbol{\tau}
=
\mu+
\|\boldsymbol{\tau}
-\mathbf{D}\mathbf{G}\mathbf{W}\|_{\mathbf{D}^{-1}}^2.
\]
Since $\mathbf{D}^{-1}$ is positive definite,
the second term is nonnegative and vanishes
precisely when
$\boldsymbol{\tau}=\mathbf{D}\mathbf{G}\mathbf{W}$.
Therefore,
\[
\mu=
\min_{\mathbf{G}^T\boldsymbol{\tau}=\mathbf{r}}
\boldsymbol{\tau}^T\mathbf{D}^{-1}
\boldsymbol{\tau}.
\]

Next, by \eqref{eq:beta-matrix},
\[
\boldsymbol{\tau}_0
=-\mathbf{D}'(\mathbf{X})[\mathbf{d}]
\mathbf{G}\mathbf{U},
\qquad
\mathbf{G}^T\boldsymbol{\tau}_0
=\mathbf{r}.
\]
Thus $\boldsymbol{\tau}_0$ is also
admissible. Taking
$\boldsymbol{\tau}=\boldsymbol{\tau}_0$
in the preceding identity yields
\[
\beta
=\boldsymbol{\tau}_0^T\mathbf{D}^{-1}
\boldsymbol{\tau}_0
=\mu+
\|\boldsymbol{\tau}_0
-\mathbf{D}\mathbf{G}\mathbf{W}
\|_{\mathbf{D}^{-1}}^2.
\]
Hence,
\[
\mu\le\beta,
\qquad
\beta-\mu
=
\|\boldsymbol{\tau}_0
-\mathbf{D}\mathbf{G}\mathbf{W}
\|_{\mathbf{D}^{-1}}^2,
\]
which proves \eqref{eq:beta-gap}.

Finally, consider the scalar material
interpolation
$\Cmat(s)=c(s)\Cmat_0$.
At each quadrature point, the corresponding
constitutive block and its directional
derivative are
\[
\mathbf{D}_q
=\omega_q c(X_q)\Cmat_0,
\qquad
\mathbf{D}'_q(\mathbf{X})[\mathbf{d}]
=\omega_q c'(X_q)d_q\Cmat_0.
\]
Let
$\mathbf{e}_q=\mathbf{G}_q\mathbf{U}$
denote the discrete strain vector at
the $q$-th quadrature point. Then
\[
\boldsymbol{\tau}_{0,q}
=-\omega_q c'(X_q)d_q\Cmat_0
\mathbf{e}_q,
\]
and
\[
\mathbf{D}_q^{-1}
=\frac{1}{\omega_q c(X_q)}
\Cmat_0^{-1}.
\]
It follows that
\begin{align*}
\beta
&=\sum_q
\boldsymbol{\tau}_{0,q}^T
\mathbf{D}_q^{-1}
\boldsymbol{\tau}_{0,q}\\
&=\sum_q\omega_q
\frac{[c'(X_q)d_q]^2}{c(X_q)}
\mathbf{e}_q^T\Cmat_0\mathbf{e}_q\\
&=\sum_q\omega_q
\frac{[c'(X_q)d_q]^2}{c(X_q)}
W_q,
\end{align*}
where
\[
W_q=
\strain_q(\mathbf{U}):
\Cmat_0:
\strain_q(\mathbf{U}).
\]
This establishes \eqref{eq:beta-local}.
Since $\beta$ depends only on the current
displacement, the design direction, and
local quadrature data, its evaluation
requires no additional global linear
solve. The proof is complete.
\end{proof}

The gap in \cref{eq:beta-gap} describes exactly when the inexpensive
coefficient is sharp: the induced stress $\boldsymbol{\tau}_0$ must be representable
as $\mathbf{D}\mathbf{G}\mathbf{W}$. The gap is not itself available without $\mathbf{W}$.
The method may use $\bar\mu=\beta$, or $\bar\mu=\mu$ after one
additional solve with the already assembled current stiffness.
\Cref{sec:history} gives an intermediate certificate from a small
history space. The positive quadrature defining $\mathbf{D}$ must be used
consistently: an arbitrary quadrature approximation to a continuous
rational integral is not automatically an upper bound.

\subsection{Phase-Field Remainder and Explicit Sufficient Step}
For $I_i=[\min(X_i,Z_i),\max(X_i,Z_i)]$, choose a certified bound
$L_i\ge\sup_{t\in I_i}\psi_0''(t)$. Taylor's integral formula gives
\begin{equation}
 \begin{split}
 E_{{\rm ph},h}(\mathbf{X}+\theta \mathbf{d})
 &\le E_{{\rm ph},h}(\mathbf{X})+\theta E_{{\rm ph},h}'(\mathbf{X})[\mathbf{d}]
                   +\theta^2\qph,\\
 \qph&=\frac{\gamma\eps}{2}\mathbf{d}^T\mathbf{K}\mathbf{d}+
        \frac{\gamma}{2\eps}\sum_i m_iL_i d_i^2,
       \qquad 0\le\theta\le1 .
 \end{split}
 \label{eq:phase-remainder}
\end{equation}
It is useful not to replace $L_i$ by its positive part.
For the obstacle finite part on $[-1,1]$, $L_i=-1$ and
\begin{equation}
 \qph=\frac{\gamma\eps}{2}\mathbf{d}^T\mathbf{K}\mathbf{d}
                  -\frac{\gamma}{2\eps}\norm{\mathbf{d}}_{\mathbf{M}}^2 ,
 \label{eq:obstacle-curvature}
\end{equation}
with equality in the phase Taylor formula.
For $\psi_0(s)=s(1-s)$ on $[0,1]$, the second term is
$-\gamma\norm{\mathbf{d}}_{\mathbf{M}}^2/\eps$.
For $\psi_0(s)=(1-s^2)^2/4$,
\begin{equation}
 L_i=3\max\{X_i^2,Z_i^2\}-1
 \label{eq:quartic-curvature}
\end{equation}
is the exact maximum on $I_i$, and may also be negative.
The obstacle indicator remains zero along every feasible segment.

Combining the preceding phase-field estimate with the compliance remainder bound yields the following computable majorant for the original discrete reduced energy.

For affine stiffness and loads, combining the preceding estimates,
with any $\bar\mu\ge\mu$, gives
\begin{equation}
 \E_h(\mathbf{X}+\theta \mathbf{d})-\E_h(\mathbf{X})
 \le-s\theta+\theta^2
           \left(\qph+\frac{\bar\mu}{1-\rho\theta}\right).
 \label{eq:rational-majorant}
\end{equation}
The phrase \emph{largest certified step} below refers to this particular
bound on a prescribed interval; the true energy may admit a larger step.

\begin{proposition}[Explicit rational step]
\label{prop:rational-step}
Let $\rho,\bar\mu\ge0$, $\mathbf{d}\ne0$, $s=-\E_h'(\mathbf{X})[\mathbf{d}]>0$, $0<\eta<1$, and
$k=(1-\eta)s$. Choose a cap $t\in(0,1]$ with $\rho t<1$ and
assume \cref{eq:rational-majorant} holds on $[0,t]$.
Write $q=\qph$ and
\[
 H(\theta)=q\theta+\frac{\bar\mu\theta}{1-\rho\theta}.
\]
The largest $\theta_T\in[0,t]$ satisfying $H(\theta_T)\le k$
is obtained as follows.
\begin{enumerate}
\item If $H(t)\le k$, set $\theta_T=t$.
\item Otherwise, if $\rho=0$, set
      $\theta_T=k/(q+\bar\mu)$.
\item Otherwise, if $\bar\mu=0$, set $\theta_T=k/q$.
\item In the remaining case define
\begin{equation}
 B_0=q+\bar\mu+k\rho,\qquad
 \Delta=(q+\bar\mu-k\rho)^2+4\bar\mu k\rho .
 \label{eq:root-coefficients}
\end{equation}
Then
\begin{equation}
 \theta_T=
 \begin{cases}
 \displaystyle\frac{2k}{B_0+\sqrt{\Delta}},&B_0\ge0,\\[6pt]
 \displaystyle\frac{\sqrt{\Delta}-B_0}{-2q\rho},&B_0<0 .
 \end{cases}
 \label{eq:rational-step}
\end{equation}
\end{enumerate}
All denominators used in their respective branches are positive.
In particular, $\theta_T>0$, and
\begin{equation}
 \E_h(\mathbf{X}+\theta_Td)
 \le\E_h(\mathbf{X})-\eta\theta_Ts .
 \label{eq:sufficient-decrease}
\end{equation}
\end{proposition}
\begin{proof}
The case $\mathbf{d}\ne0$ gives $s>0$ by \cref{lem:projection}, so $k>0$.
On the cap interval, $H(0)=0<k$ and
$\mathbf{H}''(\theta)=2\bar\mu\rho/(1-\rho\theta)^3\ge0$.
Thus $\{\theta\in[0,t]:H(\theta)\le k\}$ is an interval
starting at zero. If the cap fails, the positive crossing is unique.
The cases $\rho=0$ or $\bar\mu=0$ are linear and give the stated
positive denominators. In the remaining case, multiplication by
$1-\rho\theta>0$ gives
\[
 -q\rho\theta^2+(q+\bar\mu+k\rho)\theta-k=0 .
\]
Its crossing root is \cref{eq:rational-step};
$\Delta=B_0^2-4q\rho k$. If $B_0<0$, necessarily $q<0$,
so the second denominator is positive. The first expression uses
rationalization to avoid cancellation when $B_0\ge0$; the second
avoids cancellation when $B_0<0$. The resulting root lies in
$(0,t)$. Finally $H(\theta_T)\le(1-\eta)s$ in
\cref{eq:rational-majorant} proves \cref{eq:sufficient-decrease}.
\end{proof}

For affine positive scalar material, take $t=1$ using
\cref{lem:relative}. A guard for more general tangent certificates is
\begin{equation}
 t=\begin{cases}
 1,&\rho=0,\\
 \min\{1,(1-\nu)/\rho\},&\rho>0,
 \end{cases}
 \qquad 0<\nu<1 .
 \label{eq:tangent-cap}
\end{equation}
Then $1-\rho\theta\ge\nu$ on $[0,t]$.
A simpler sufficient step, useful both in implementations and proofs, is
\begin{equation}
 Q_T=\max\left\{0,q+\frac{\bar\mu}{1-\rho t}\right\},\qquad
 \theta_{T,0}=\min\left\{t,\frac{k}{Q_T}\right\}.
 \label{eq:simple-tangent}
\end{equation}
The ratio is omitted when $Q_T=0$.
The rational step satisfies $\theta_T\ge\theta_{T,0}$.
Thus the refinement cannot worsen the step certified by the
constant-denominator bound using the same cap.
Neither formula involves a trial displacement solve or an iterative
root search for the actual energy.

\section{Explicit energy certificates for nonlinear material interpolation}
\label{sec:nonlinear}
The explicit sufficient-decrease construction developed in the preceding section relies on an affine representation of the stiffness matrix along the design direction. In practical topology optimization, however, nonlinear material interpolation laws, such as SIMP, are commonly employed. This section extends the energy-certificate approach to such nonlinear laws. We first develop two complementary bounds for the reduced compliance: a tangent-stiffness certificate for convex material interpolation and a complementary-energy certificate applicable to general positive material laws. We then specialize the latter to SIMP interpolation and discuss how the resulting independently certified step sizes can be combined. Both approaches determine a sufficient-decrease step using the current elastic state, without requiring elasticity solves at trial designs.
\subsection{Energy certificates for nonlinear material laws}

A representative convex interpolation is the SIMP law
\begin{equation}
 c(s)=c_{\min}+(c_{\max}-c_{\min})
       \left(\frac{s-a}{b-a}\right)^p,\qquad p\ge1,
 \label{eq:simp}
\end{equation}
where $0<c_{\min}<c_{\max}$ and $s=b$ represents solid material.

\noindent\textbf{Convex material interpolation.}
\begin{theorem}[Convex nonlinear material certificate]
\label{thm:convex-material}
Assume fixed loads and a positive convex $C^1$ scalar function
$c:[a,b]\to(0,\infty)$. Let $\mathbf{B}=\mathbf{A}'(\mathbf{X})[\mathbf{d}]$ and define
$\rho$ by \cref{eq:rho}. Then, for $0\le\theta\le1$ with
$\rho\theta<1$,
\begin{equation}
 C_h(\mathbf{X}+\theta \mathbf{d})
 \le C_h(\mathbf{X})+\theta C_h'(\mathbf{X})[\mathbf{d}]
                  +\frac{\theta^2\mu}{1-\rho\theta},
 \qquad
 \mu=(\mathbf{B}\mathbf{U})^TA^{-1}(\mathbf{B}\mathbf{U})\le\beta .
 \label{eq:convex-tangent}
\end{equation}
Consequently \cref{eq:rational-majorant,eq:rational-step} remain
valid with $\bar\mu=\beta$, or with the optional sharper coefficient
$\mu$, and the cap in \cref{eq:tangent-cap}.
\end{theorem}
\begin{proof}
Convexity gives
$c(X_q+\theta d_q)\ge c(X_q)+\theta c'(X_q)d_q$.
By positive quadrature,
\[
 \mathbf{A}(\mathbf{X}+\theta \mathbf{d})\succeq \mathbf{A}+\theta \mathbf{B}
                  \succeq(1-\rho\theta)\mathbf{A}\succ0 .
\]
For a fixed load, inverse monotonicity implies
\[
 \mathbf{F}^TA(\mathbf{X}+\theta \mathbf{d})^{-1}\mathbf{F}
 \le \mathbf{F}^T(\mathbf{A}+\theta \mathbf{B})^{-1}\mathbf{F} .
\]
Apply \cref{lem:affine} to the affine tangent matrix with $b_{\mathbf{F}}=0$,
then \cref{lem:relative,prop:beta}.
\end{proof}

This result covers SIMP \cref{eq:simp} for every $p\ge1$.
No extra positive term proportional to $\sup c''$ is needed:
the nonlinear material curvature has the favorable sign for this
upper bound. When $c$ is $C^2$,
\begin{equation}
 C_h''(\mathbf{X})[\mathbf{d},\mathbf{d}]=2\mu-\mathbf{U}^TA''(\mathbf{X})[\mathbf{d},\mathbf{d}]\mathbf{U} ,
 \label{eq:nonlinear-hessian}
\end{equation}
so $\mu=C_h''[\mathbf{d},\mathbf{d}]/2$ is an affine-law identity only.
For $c(t)=c_0+\kappa_0t^p$ in density coordinates, a feasible
endpoint has $\delta t_q\ge-t_q$. Thus
\[
 \rho\le
 \max_q\frac{p\kappa_0t_q^p}{c_0+\kappa_0t_q^p}\le p .
\]
The tangent positivity guard is therefore bounded below by
$\min\{1,(1-\nu)/p\}$. The energy-based part of the step can still
be much smaller; this guard estimate is not an efficiency theorem.

The tangent-stiffness certificate provides a direct extension of the affine-stiffness analysis to convex material interpolation laws. For a general positive interpolation function, however, convexity may not hold, and the tangent stiffness need not provide a lower bound for the actual stiffness matrix. To address this limitation, we derive an alternative certificate based on the complementary-energy principle. This construction applies without assuming convexity of the material interpolation function.

\medskip
\noindent\textbf{General positive material laws.}

For a current design $\mathbf{X}$, define its equilibrated quadrature stress
\[
 \boldsymbol{\Sigma}_{\mathbf{X}}=\mathbf{D}(\mathbf{X})\mathbf{G}\mathbf{U}(\mathbf{X}),\qquad \mathbf{G}^T\boldsymbol{\Sigma}_{\mathbf{X}}=\mathbf{F} .
 \]

\begin{proposition}[Complementary-energy majorant and gap]
\label{prop:complementary}
For any feasible $\mathbf{Y}$, define
\begin{equation}
 \widehat C_{\mathbf{X}}(\mathbf{Y})=\boldsymbol{\Sigma}_{\mathbf{X}}^T\mathbf{D}(\mathbf{Y})^{-1}\boldsymbol{\Sigma}_{\mathbf{X}} .
 \label{eq:complementary-majorant}
\end{equation}
Then
\begin{equation}
 \begin{split}
 C_h(\mathbf{Y})&\le\widehat C_{\mathbf{X}}(\mathbf{Y}),\\
 \widehat C_{\mathbf{X}}(\mathbf{Y})-C_h(\mathbf{Y})
 &=\norm{\boldsymbol{\Sigma}_{\mathbf{X}}-\mathbf{D}(\mathbf{Y})\mathbf{G}\mathbf{U}(\mathbf{Y})}_{\mathbf{D}(\mathbf{Y})^{-1}}^2 .
 \end{split}
 \label{eq:complementary-gap}
\end{equation}
Equality holds at $\mathbf{Y}=\mathbf{X}$, as does equality of first derivatives.
For scalar material,
\begin{equation}
 \widehat C_{\mathbf{X}}(\mathbf{Y})=
 \sum_q\omega_q c(X_q)^2W_q\,R(Y_q),\qquad R(s)=\frac1{c(s)} .
 \label{eq:reciprocal-majorant}
\end{equation}
\end{proposition}
\begin{proof}
Expand the square on the right of \cref{eq:complementary-gap}.
Using $\mathbf{G}^T\boldsymbol{\Sigma}_{\mathbf{X}}=\mathbf{F}$ and $\mathbf{A}(\mathbf{Y})\mathbf{U}(\mathbf{Y})=\mathbf{F}$, its cross term is
$-2\mathbf{F}^TU(\mathbf{Y})$ and its last term is $\mathbf{F}^TU(\mathbf{Y})$.
This proves the identity. At $\mathbf{Y}=\mathbf{X}$ the difference vanishes.
Differentiating the majorant there gives
$-\mathbf{U}(\mathbf{X})^TG^TD'(\mathbf{X})[\mathbf{d}]\mathbf{G}\mathbf{U}(\mathbf{X})=C_h'(\mathbf{X})[\mathbf{d}]$.
The scalar formula follows by expanding the constitutive blocks.
\end{proof}

This is an algebraic equilibrium statement for the chosen finite
element model; it needs no additional stress reconstruction.
The complementary-energy principle itself is established in
structural optimization; see, for example, \cite{Peeters2018}.
Here it supplies a cheap finite-step remainder certificate.

\begin{theorem}[Reciprocal-curvature certificate]
\label{thm:reciprocal}
Let $c$ be positive and $C^2$ on $[a,b]$, without a convexity
assumption. Put
\[
 I_q=[\min(X_q,Z_q),\max(X_q,Z_q)],\qquad
 \kappa_q\ge\max_{t\in I_q}R''(t),
 \quad R''=\frac{2(c')^2}{c^3}-\frac{c''}{c^2}.
\]
Here $\kappa_q$ is a certified upper bound, not an unverified sampled
maximum. Define the signed coefficient
\begin{equation}
 \brec=\frac12\sum_q\omega_qc(X_q)^2W_q\kappa_qd_q^2 .
 \label{eq:reciprocal-coefficient}
\end{equation}
For every $0\le\theta\le1$,
\begin{equation}
 C_h(\mathbf{X}+\theta \mathbf{d})
 \le C_h(\mathbf{X})+\theta C_h'(\mathbf{X})[\mathbf{d}]+\theta^2\brec .
 \label{eq:reciprocal-remainder}
\end{equation}
With $k=(1-\eta)s$, the explicit step
\begin{equation}
 Q_R=\max\{0,\qph+\brec\},\qquad
 \theta_R=\min\left\{1,\frac{k}{Q_R}\right\}
 \label{eq:reciprocal-step}
\end{equation}
satisfies \cref{eq:sufficient-decrease}, with the ratio omitted
when $Q_R=0$.
\end{theorem}
\begin{proof}
Taylor's integral formula on $I_q$ gives
\[
 R(X_q+\theta d_q)
 \le R(X_q)+\theta R'(X_q)d_q+
                      \tfrac12\kappa_q\theta^2d_q^2 .
\]
Multiply by the nonnegative coefficient
$\omega_qc(X_q)^2W_q$ and sum. Apply
\cref{prop:complementary}, including equality of value and derivative
at $\mathbf{X}$. This proves \cref{eq:reciprocal-remainder}.
Adding \cref{eq:phase-remainder} bounds the total increment by
$-s\theta+Q_R\theta^2$; \cref{eq:reciprocal-step} gives the claim.
\end{proof}

The coefficient $\brec$ may be negative. Retaining its sign improves
the certificate and is legitimate because this is a one-sided
upper bound. Unlike the tangent estimate, the reciprocal estimate
requires no tangent-stiffness positivity guard. For a general analytic
material formula, certified interval arithmetic or analytic derivative
bounds can supply $\kappa_q$. The theorem requires such a bound as
input; mere $C^2$ regularity does not provide a black-box formula for
its numerical evaluation.

\subsection{SIMP specialization and step-size selection}
\label{subsec:simp-curvature}
Consider $c(t)=c_0+\kappa_0t^p$, $0\le t\le1$, with
$c_0,\kappa_0>0$. For integer $p\ge2$,
\begin{equation}
 R''(t)=
 \frac{\kappa_0p\,t^{p-2}
       \{(p+1)\kappa_0t^p-(p-1)c_0\}}
      {(c_0+\kappa_0t^p)^3}.
 \label{eq:simp-reciprocal-second}
\end{equation}
The endpoint value at zero is interpreted by continuity.

\begin{proposition}[At most four evaluations for an exact interval bound]
\label{prop:simp-curvature}
On any closed interval $I\subset[0,1]$, the exact maximum of
\cref{eq:simp-reciprocal-second} is obtained by evaluating it at the
two endpoints and at those of
\begin{equation}
 y_\pm=\frac{2(p^2-1)\pm p\sqrt{3(p^2-1)}}{(p+1)(p+2)},
 \qquad
 t_\pm=\left(\frac{c_0y_\pm}{\kappa_0}\right)^{1/p}
 \label{eq:simp-critical}
\end{equation}
that are real and lie in $I$.
For $p=1$, the maximum is attained at the lower endpoint.
\end{proposition}
\begin{proof}
For $t>0$, differentiation of \cref{eq:simp-reciprocal-second}
and substitution $y=\kappa_0t^p/c_0$ show that its interior
critical points satisfy
\[
 -(p+1)(p+2)y^2+4(p^2-1)y-(p-1)(p-2)=0 .
\]
Solving this quadratic gives \cref{eq:simp-critical}; a maximum
of a continuous differentiable function on an interval is at an
endpoint or an interior critical point. At zero the endpoint
evaluation already suffices. For $p=1$,
$R''(t)=2\kappa_0^2/(c_0+\kappa_0t)^3$ is decreasing.
\end{proof}

For $p=3$, $y_\pm=(8\pm3\sqrt6)/10$.
For $p=2$, $y_-=0$ and $y_+=1$.
The cost is constant per quadrature point.
For the coordinate $t=(s-a)/(b-a)$, multiply density second
derivatives by $(b-a)^{-2}$, or use density increments
$d_t=d_s/(b-a)$ in \cref{eq:reciprocal-coefficient}, but not both.
The convex tangent theorem still covers $1<p<2$; the $C^2$
endpoint argument above is not used in that case.

For SIMP interpolation, both the tangent-stiffness and reciprocal-curvature certificates are available. Since these certificates rely on different upper bounds for the compliance remainder, neither is necessarily sharper in every iteration. We therefore compute their admissible step sizes independently and select the larger certified candidate.
When both material certificates apply, compute their candidates
independently and choose
\begin{equation}
 \theta=\max\{\theta_T,\theta_R\}.
 \label{eq:max-candidates}
\end{equation}
This is valid because the selected number is one of two already
certified steps with the same decrease parameter $\eta$.
It is unnecessary to impose the tangent guard on a step selected
by the reciprocal certificate. The same statement holds with the
simpler tangent candidate $\theta_{T,0}$.
Choosing the larger candidate requires no energy evaluation.

\section{The explicit algorithm and convergence analysis}
\label{sec:algorithm}
The directional energy certificates in
\cref{sec:remainder,sec:nonlinear} now provide a complete algorithm
and a common basis for its analysis. Throughout this section, the
mesh, quadrature, and discrete spaces are fixed, and the load vector
$\mathbf{F}$ is independent of the design. We first establish
well-posedness of each update, preservation of the box and mass
constraints, and dissipation of the original discrete reduced energy.
We then prove a uniform positive lower bound for the accepted
relaxation parameters and use it to obtain convergence to the
discrete KKT set. Finally, under an additional Kurdyka--\L ojasiewicz
condition, we establish finite length and convergence of the whole
sequence to a single KKT point. The assumptions needed for the
successive conclusions are introduced where they are used.

\subsection{Algorithm and one-step structure preservation}
\label{subsec:algorithm-structure}
Choose a feasible $\mathbf{X}^0$, $0<\eta<1$, $0<\nu<1$, and
$0<\alpha_{\min}\le\alpha_n\le\alpha_{\max}<\infty$.
The following defines the main fixed-load algorithm.

\medskip
\noindent\fbox{\begin{minipage}{0.94\linewidth}
\textbf{Algorithm 1: projected direction with certified explicit relaxation}
\begin{enumerate}
\item At $\mathbf{X}^n$, solve $\mathbf{A}(\mathbf{X}^n)\mathbf{U}^n=\mathbf{F}$, or reuse the state already
      computed at the end of the preceding iteration.
      Form $\mathbf{p}^n=\nabla\E_h(\mathbf{X}^n)$ by \cref{eq:gradient-discrete}.
\item Set $\mathbf{Z}^n=P_{\Kset_h}^{\mathbf{M}}(\mathbf{X}^n-\alpha_n\mathbf{M}^{-1}\mathbf{p}^n)$ by
      \cref{eq:clip,eq:projection-root}. Put
      $\mathbf{d}^n=\mathbf{Z}^n-\mathbf{X}^n$ and $s_n=-(\mathbf{p}^n)^T\mathbf{d}^n$.
      If $\mathbf{d}^n=\mathbf{0}$, terminate at a KKT point.
\item Compute $\qph^n$ from \cref{eq:phase-remainder}.
      For affine/convex material, compute $\rho_n,\beta_n$
      and the tangent candidate \cref{eq:rational-step}
      or \cref{eq:simple-tangent}.
      Optionally replace $\beta_n$ by the sensitivity coefficient
      $\mu_n$ or its history refinement.
\item For a general positive $C^2$ material law, compute a certified
      $\brec^n$ and $\theta_R^n$ from
      \cref{eq:reciprocal-coefficient,eq:reciprocal-step}.
      If both certificates are used, select the larger candidate.
\item Update $\mathbf{X}^{n+1}=\mathbf{X}^n+\theta_n\mathbf{d}^n$.
      The new state is solved once when needed for the next
      gradient or for output. It is not needed to choose $\theta_n$.
\end{enumerate}
\end{minipage}}
\medskip

Step 3 or step 4 must provide at least one valid certificate.
All choices in the algorithm, including the certificate and
$\alpha_n$, are considered specified before asserting uniqueness
of a step.

\begin{theorem}[Well-posedness, bounds, exact mass, and original energy]
\label{thm:onestep}
Assume the fixed discrete model is coercive, $c\ge c_*>0$, and
the hypotheses of the selected certificate hold.
For any $\mathbf{X}^n\in\Kset_h$, Algorithm 1 either terminates at a
discrete KKT point or produces a well-defined $\mathbf{X}^{n+1}$ with
$0<\theta_n\le1$. It satisfies
\begin{equation}
 \begin{gathered}
 a\le X_i^{n+1}\le b,\qquad \mathbf{w}^T\mathbf{X}^{n+1}=m_0,\qquad
 a\le\phi_{\mathbf{X}^{n+1}}(\mathbf{x})\le b\quad(\mathbf{x}\in\Omega),\\
 \E_h(\mathbf{X}^{n+1})+\eta\theta_ns_n\le\E_h(\mathbf{X}^n),\\
 \E_h(\mathbf{X}^{n+1})
 +\frac{\eta}{\alpha_n\theta_n}
          \norm{\mathbf{X}^{n+1}-\mathbf{X}^n}_{\mathbf{M}}^2
 \le\E_h(\mathbf{X}^n).
 \end{gathered}
 \label{eq:structure-all}
\end{equation}
Only global linear systems are solved.
The version using $\beta_n$ or $\brec^n$ requires one state
solution per accepted design and no sensitivity or trial-state solve.
\end{theorem}
\begin{proof}
Coercivity gives the unique elastic state; optional sensitivity
systems have the same positive definite matrix.
The projection is unique by \cref{lem:projection}. If $\mathbf{d}^n=\mathbf{0}$,
that lemma and \cref{eq:discrete-KKT} give termination at KKT.
Otherwise $s_n>0$. All certificate coefficients are finite.
\Cref{prop:rational-step,thm:reciprocal} or the simple quadratic
rule gives a strictly positive step at most one.
Convexity of $\Kset_h$ implies $\mathbf{X}^{n+1}\in\Kset_h$.
On each simplex a $P_1$ function is a convex combination of its
nodal values; hence the pointwise bounds follow without any acute
mesh assumption. The exact integral identity after
\cref{eq:discrete-K} proves exact discrete mass.
Each certificate proves the second line of \cref{eq:structure-all}.
Finally, $s_n\ge\norm{\mathbf{d}^n}_{\mathbf{M}}^2/\alpha_n$ and
$\mathbf{X}^{n+1}-\mathbf{X}^n=\theta_n\mathbf{d}^n$ prove its third line.
\end{proof}

\begin{remark}[Meaning of the energy claim]
The dissipated quantity is the original quadrature-discrete
reduced energy \cref{eq:discrete-energy}, with elasticity at the
accepted design. It is neither an auxiliary-variable modified
energy nor a frozen-displacement surrogate.
The certificates prove this decrease before that new state is
computed. The theorem does not assert unconditional decrease
for an arbitrarily prescribed, undamped time step.
\end{remark}

\begin{remark}[Optimization iteration versus time integrator]
With $\alpha_n=\tau_n/\eps$, the last coefficient in
\cref{eq:structure-all} is $\eta\eps/(\tau_n\theta_n)$.
Nevertheless,
\[
 \mathbf{X}+\theta\{P_{\Kset_h}^{\mathbf{M}}(\mathbf{X}-\alpha\mathbf{g})-\mathbf{X}\}
 \ne P_{\Kset_h}^{\mathbf{M}}(\mathbf{X}-\theta\alpha\mathbf{g})
 \quad\text{in general}.
\]
Thus $\theta\tau$ is not automatically an exact effective step
of projected Euler at changing active sets.
We analyze a relaxed projected-gradient optimization algorithm;
a temporal convergence order for the continuum flow is not claimed.
\end{remark}

\subsection{Uniform step bounds and convergence to the KKT set}
\label{sec:convergence}
\label{subsec:stationarity}
The one-step energy inequality alone does not exclude stagnation
caused by vanishing relaxation parameters. To derive stationarity
of the limiting designs, we first show that the accepted parameters
remain uniformly positive under fixed-mesh regularity and bounded
certificate selection. This connects the energy decrease to the
size of the projected direction and yields the KKT convergence
result below.

\begin{assumption}[Discrete regularity and certificate selection]
\label{ass:discrete}
The mesh, quadrature, and discrete spaces are fixed, and $\Kset_h$
is nonempty. The state matrices are uniformly positive definite on
$\Kset_h$. The finite phase potential is $C^2$ on $[a,b]$.
The projection parameter satisfies
$0<\alpha_{\min}\le\alpha_n\le\alpha_{\max}<\infty$.
At least one of the following certificate families is used:
\begin{enumerate}
\item The affine/convex tangent family with positive $C^1$ scalar
      material, with $\mu_n\le\bar\mu_n\le\beta_n$, and with
      \cref{eq:tangent-cap}; for affine material the full cap
      $t_n=1$ is also allowed.
\item The reciprocal family with positive $C^2$ scalar material
      and certified local bounds $\kappa_q^n$ that are uniformly
      bounded over all iterations.
\end{enumerate}
The chosen $L_i^n$ in \cref{eq:phase-remainder} are also uniformly
bounded. All state solves and projections are exact in this analysis.
\end{assumption}

The exact local maxima of continuous second derivatives satisfy
the required uniform bounds automatically. The assumption excludes
an arbitrarily inflated estimator that grows with the iteration index.
It does not require computing a global Hessian bound to run the method.

\begin{lemma}[Fixed-mesh coefficient bounds]
\label{lem:uniform}
Under \cref{ass:discrete}, there are constants independent of $n$
such that, for $\mathbf{d}=\mathbf{d}^n$,
\begin{equation}
 \begin{gathered}
 0\le\bar\mu_n\le\beta_n\le C_\beta\norm{\mathbf{d}}_{\mathbf{M}}^2,\qquad
 |\qph^n|\le C_{\rm ph}\norm{\mathbf{d}}_{\mathbf{M}}^2,\\
 |\brec^n|\le C_{\rm rec}\norm{\mathbf{d}}_{\mathbf{M}}^2
       \quad\text{when that certificate is used},\qquad
 0\le\rho_n\le\rho_*<\infty .
 \end{gathered}
 \label{eq:uniform-coefficients}
\end{equation}
There are $t_*>0$ and $\delta_*>0$ such that every tangent
cap satisfies $t_n\ge t_*$ and $1-\rho_nt_n\ge\delta_*$.
\end{lemma}
\begin{proof}
Compactness of $\Kset_h$, continuity, and uniform positive
definiteness bound $\mathbf{U}(\mathbf{X})=\mathbf{A}(\mathbf{X})^{-1}\mathbf{F}$ and all finitely many
quadrature strain energies $W_q(\mathbf{X})$.
The maps $\mathbf{d}\mapsto d_q$ are fixed linear maps.
Bounds on $c'$ and $1/c$ in \cref{eq:beta-local} therefore imply
the first estimate. Finite-dimensional norm equivalence and the
bounded $L_i^n$ give the second estimate; more explicitly,
\[
 \mathbf{d}^T\mathbf{K}\mathbf{d}\le\lambda_{\max}(\mathbf{M}^{-1/2}\mathbf{K}\mathbf{M}^{-1/2})\norm{\mathbf{d}}_{\mathbf{M}}^2 .
\]
The bounded coefficients in \cref{eq:reciprocal-coefficient}
give the third estimate.
Since $|d_q|\le b-a$ and $c\ge c_*$,
$\rho_n\le(b-a)\max_{[a,b]}|c'|/c_*$.
For the guarded cap, one can take
$t_*=\min\{1,(1-\nu)/\rho_*\}$ and $\delta_*=\nu$,
with the quotient omitted if $\rho_*=0$.
For affine material with full cap, $t_*=1$ and
$\delta_*=c_*/c^*$ are valid.
If both choices are permitted, take the smaller constants.
\end{proof}

The preceding estimates show that the remainder coefficients are
at most quadratic in the projected direction. Combined with the
projection decrease estimate, this scaling prevents the explicit
relaxation parameter from tending to zero merely because the
direction becomes small.

\begin{theorem}[Uniformly positive explicit steps]
\label{thm:step-lower}
Under \cref{ass:discrete}, there is $\theta_*>0$, independent
of $n$, such that every nonterminating step has $\theta_n\ge\theta_*$.
For example, if $Q_n\le C_Q\norm{\mathbf{d}^n}_{\mathbf{M}}^2$ bounds the
nonnegative quadratic coefficient of the selected simple certificate
and its cap is at least $t_*$, then
\begin{equation}
 \theta_*=
 \min\left\{t_*,\frac{1-\eta}{\alpha_{\max}C_Q}\right\}>0
 \label{eq:theta-lower}
\end{equation}
is valid, with the second restriction omitted when $C_Q=0$.
\end{theorem}
\begin{proof}
For the tangent family,
$Q_T^n\le\max\{0,\qph^n+\beta_n/\delta_*\}
\le C_Q\norm{\mathbf{d}^n}_{\mathbf{M}}^2$ by \cref{lem:uniform}.
For the reciprocal family the same statement follows from
$Q_R^n=\max\{0,\qph^n+\brec^n\}$, with cap one.
The projection gives $s_n\ge\norm{\mathbf{d}^n}_{\mathbf{M}}^2/\alpha_{\max}$.
Substitution into the simple step proves \cref{eq:theta-lower}.
The rational tangent step is no smaller than its simple
counterpart. Selecting the larger of certified candidates also
preserves a positive lower bound.
\end{proof}

These constants may deteriorate as $h\to0$, $\eps\to0$, or
$c_*\to0$. No step bound uniform in these parameters is asserted.
In particular, for a shape-regular quasi-uniform mesh, the phase
gradient contribution contains a constant of order
$\gamma\eps h^{-2}$; the proof is deliberately at a fixed mesh.

With the uniform lower bound established, the one-step energy
inequality controls the sum of the squared projected directions.
We express the resulting stationarity convergence through the
projected-gradient mapping at the computed parameter,

\begin{equation}
 \bm{\mathcal G}_n=\frac{\mathbf{X}^n-\mathbf{Z}^n}{\alpha_n}=-\frac{\mathbf{d}^n}{\alpha_n}.
 \label{eq:projected-residual}
\end{equation}
Let $\mathcal S_h$ denote the set of all points satisfying
\cref{eq:stationary-VI}, equivalently the discrete KKT system.

\begin{theorem}[Global stationarity convergence and residual bound]
\label{thm:cluster}
Under \cref{ass:discrete}, either Algorithm 1 terminates at a KKT
point or its infinite sequence has the following properties:
\begin{enumerate}
\item $\E_h(\mathbf{X}^n)$ decreases to a finite value $E_\infty$, and
\begin{equation}
 \sum_{n=0}^\infty\norm{\mathbf{d}^n}_{\mathbf{M}}^2
 \le\frac{\alpha_{\max}
             \{\E_h(\mathbf{X}^0)-E_\infty\}}{\eta\theta_*}<\infty.
 \label{eq:square-summable}
\end{equation}
\item $\bm{\mathcal G}_n\to0$ and every accumulation point belongs
      to $\mathcal S_h$. Moreover,
      $\dist_{\mathbf{M}}(\mathbf{X}^n,\mathcal S_h)\to0$.
\item If $E_{\min}=\min_{\Kset_h}\E_h$, then for every $N\ge1$,
\begin{equation}
 \min_{0\le n<N}\norm{\bm{\mathcal G}_n}_{\mathbf{M}}^2
 \le
 \frac{\E_h(\mathbf{X}^0)-E_{\min}}
      {\eta\theta_*\alpha_{\min}N}.
 \label{eq:residual-rate}
\end{equation}
\end{enumerate}
\end{theorem}
\begin{proof}
Continuity on the compact feasible set bounds the energy below.
\Cref{eq:structure-all,thm:step-lower} imply
\[
 \E_h(\mathbf{X}^n)-\E_h(\mathbf{X}^{n+1})
 \ge\frac{\eta\theta_*}{\alpha_{\max}}\norm{\mathbf{d}^n}_{\mathbf{M}}^2 .
\]
Summation proves \cref{eq:square-summable}. Thus $\mathbf{d}^n\to0$,
$\bm{\mathcal G}_n\to0$, and $\mathbf{X}^{n+1}-\mathbf{X}^n\to0$.
Take any subsequence $\mathbf{X}^{n_j}\to \mathbf{X}^*$, which exists by
compactness. Projection optimality gives, for every $\mathbf{V}\in\Kset_h$,
\[
 \mathbf{p}(\mathbf{X}^{n_j})^T(\mathbf{V}-\mathbf{Z}^{n_j})
 +\alpha_{n_j}^{-1}(\mathbf{d}^{n_j})^T\mathbf{M}(\mathbf{V}-\mathbf{Z}^{n_j})\ge0 .
\]
Since $\mathbf{Z}^{n_j}=\mathbf{X}^{n_j}+\mathbf{d}^{n_j}\to \mathbf{X}^*$ and
$\alpha_{n_j}\ge\alpha_{\min}$, continuity permits passage to
the limit:
$\mathbf{p}(\mathbf{X}^*)^T(\mathbf{V}-\mathbf{X}^*)\ge0$.
The polyhedral normal-cone representation gives the multipliers
in \cref{eq:discrete-KKT}; no strict complementarity is needed.
If the distance to $\mathcal S_h$ did not tend to zero,
a separated subsequence would have a cluster point in
$\mathcal S_h$, a contradiction.
Finally,
\[
 \E_h(\mathbf{X}^n)-\E_h(\mathbf{X}^{n+1})
 \ge\eta\theta_*\alpha_n\norm{\bm{\mathcal G}_n}_{\mathbf{M}}^2
 \ge\eta\theta_*\alpha_{\min}\norm{\bm{\mathcal G}_n}_{\mathbf{M}}^2 .
\]
Summing through $N-1$ proves \cref{eq:residual-rate}.
\end{proof}

The estimate in \cref{eq:residual-rate} gives an $O(N^{-1})$
bound for the smallest squared stationarity residual among the
first $N$ iterates. The conclusion is convergence to the KKT set;
it does not assert optimality with respect to a global minimizer
or convergence of the entire sequence to one point. The latter
requires an additional geometric property of the discrete energy,
which we address next.

\subsection{Whole-sequence convergence under a KL condition}
\label{subsec:KL}
We strengthen the preceding result by combining the established
energy decrease with a KL inequality. The key point is that
projection optimality supplies a subgradient estimate at
$\mathbf{Z}^n$, whereas the accepted iterate is
$\mathbf{X}^{n+1}=\mathbf{X}^n+\theta_n\mathbf{d}^n$.
The proof therefore compares the energy at the projected point
with that at the current design, and combines this comparison
with sufficient decrease along the accepted update.
We first state the argument under a KL assumption and
then verify that assumption for integer SIMP interpolation and
polynomial phase potentials.

Let
\[
 f_h(\mathbf{X})=\E_h(\mathbf{X})+I_{\Kset_h}(\mathbf{X}).
\]
On $\Kset_h$ its limiting subdifferential is
$\partial f_h(\mathbf{X})=\mathbf{p}(\mathbf{X})+N_{\Kset_h}(\mathbf{X})$, where the normal is
understood in Euclidean dual coordinates.
For a dual vector $\mathbf{v}$, set
$\norm{\mathbf{v}}_{\mathbf{M}^{-1}}=(\mathbf{v}^T\mathbf{M}^{-1}\mathbf{v})^{1/2}$ and use the associated
distance to $\partial f_h$.
Let $\mathcal L$ be the compact set of accumulation points.
By \cref{thm:cluster}, $\E_h=E_\infty$ on $\mathcal L$.

We use the power form of the Kurdyka--\L ojasiewicz (KL)
inequality: there exist $C_{\rm KL}>0$, $\kappa\in[0,1)$,
and a neighborhood of $\mathcal L$ such that
\begin{equation}
 [f_h(\mathbf{Y})-E_\infty]^\kappa
 \le C_{\rm KL}\dist_{\mathbf{M}^{-1}}(\mathbf{0},\partial f_h(\mathbf{Y}))
 \quad\text{when }0<f_h(\mathbf{Y})-E_\infty\text{ is sufficiently small}.
 \label{eq:KL}
\end{equation}
For semialgebraic functions this local property can be made uniform
on a compact constant-value set. This uses the established
nonsmooth KL theory \cite{BolteDaniilidisLewis2007,AttouchBolteSvaiter2013}.
The following proof uses this inequality at the projected point
and transfers its control to the accepted sequence through an
energy comparison with the current design.

\begin{theorem}[Finite length and convergence to one discrete KKT point]
\label{thm:whole-sequence}
In addition to \cref{ass:discrete}, assume the mass-metric gradient
$\mathbf{g}=\mathbf{M}^{-1}\mathbf{p}$ is Lipschitz on $\Kset_h$ and that \cref{eq:KL}
holds. Then the sequence generated by Algorithm 1 has finite length,
\begin{equation}
 \sum_{n=0}^\infty\norm{\mathbf{X}^{n+1}-\mathbf{X}^n}_{\mathbf{M}}<\infty,
 \label{eq:finite-length}
\end{equation}
and converges to a single discrete KKT point.
\end{theorem}
\begin{proof}
Finite termination is already covered, so consider an infinite
nonstationary sequence. Let $L$ be a Lipschitz constant for $\mathbf{g}$.
Projection optimality gives
\[
 \boldsymbol{\xi}^n=-\mathbf{p}(\mathbf{X}^n)-\alpha_n^{-1}\mathbf{M}\mathbf{d}^n
                  \in N_{\Kset_h}(\mathbf{Z}^n).
\]
Therefore
\begin{equation}
 \dist_{\mathbf{M}^{-1}}(\mathbf{0},\partial f_h(\mathbf{Z}^n))
 \le\norm{\mathbf{p}(\mathbf{Z}^n)-\mathbf{p}(\mathbf{X}^n)-\alpha_n^{-1}\mathbf{M}\mathbf{d}^n}_{\mathbf{M}^{-1}}
 \le (L+\alpha_{\min}^{-1})\norm{\mathbf{d}^n}_{\mathbf{M}} .
 \label{eq:KL-relative-error}
\end{equation}
The smooth Taylor bound along the feasible segment gives
\begin{equation}
 |\E_h(\mathbf{Z}^n)-\E_h(\mathbf{X}^n)|
 \le s_n+\tfrac L2\norm{\mathbf{d}^n}_{\mathbf{M}}^2
 \le C_s s_n,\qquad C_s=1+\tfrac L2\alpha_{\max}.
 \label{eq:KL-energy-comparison}
\end{equation}
Set $e_n=\E_h(\mathbf{X}^n)-E_\infty$.
If any $e_n=0$, sufficient decrease forces $\mathbf{d}^n=\mathbf{0}$ and the
sequence becomes stationary. Otherwise $e_n>0$ and $e_n\to0$.
Both $\mathbf{X}^n$ and $\mathbf{Z}^n=\mathbf{X}^n+\mathbf{d}^n$ approach $\mathcal L$ in
distance, and their energies approach $E_\infty$.
Consequently the uniform KL inequality applies to all sufficiently
late $\mathbf{Z}^n$ with positive energy excess.

Put $q_*=\max\{\kappa,1/2\}<1$.
For sufficiently large $n$ we have $e_n\le1$.
There are two cases:
\begin{enumerate}
\item If $e_n\le2C_s s_n$, then
      $e_n^{q_*}\le e_n^{1/2}\le(2C_s)^{1/2}\sqrt{s_n}$.
\item If $e_n>2C_s s_n$, \cref{eq:KL-energy-comparison} implies
      $\E_h(\mathbf{Z}^n)-E_\infty\ge e_n/2>0$.
      Combining \cref{eq:KL,eq:KL-relative-error} and
      $\norm{\mathbf{d}^n}_{\mathbf{M}}\le\sqrt{\alpha_{\max}s_n}$ gives
      $e_n^\kappa\le C\sqrt{s_n}$, hence
      $e_n^{q_*}\le C\sqrt{s_n}$.
\end{enumerate}
In either case, for one constant $C_0$ and all sufficiently late $n$,
\begin{equation}
 e_n^{q_*}\le C_0\sqrt{s_n}.
 \label{eq:KL-descent-link}
\end{equation}
Concavity of $r\mapsto r^{1-q_*}$ and sufficient decrease yield
\begin{align*}
 e_n^{1-q_*}-e_{n+1}^{1-q_*}
 &\ge(1-q_*)e_n^{-q_*}(e_n-e_{n+1})\\
 &\ge\frac{(1-q_*)\eta}{C_0}\theta_n\sqrt{s_n}\\
 &\ge\frac{(1-q_*)\eta}{C_0\sqrt{\alpha_{\max}}}
                       \norm{\mathbf{X}^{n+1}-\mathbf{X}^n}_{\mathbf{M}} .
\end{align*}
Summation telescopes and proves \cref{eq:finite-length}.
Thus $\mathbf{X}^n$ is Cauchy and has a unique limit.
\Cref{thm:cluster} identifies that limit as a discrete KKT point.
\end{proof}

\begin{corollary}[Integer SIMP and polynomial phase potentials]
\label{cor:simp-convergence}
Let $c$ be positive affine, or let it be the SIMP law
\cref{eq:simp} with integer $p\ge2$, and let $\psi_0$ be the
obstacle finite part or a polynomial double well.
With the certified bounds specified above, Algorithm 1 converges
to a discrete KKT point from every feasible initial design.
\end{corollary}
\begin{proof}
The entries of $\mathbf{A}(\mathbf{X})$ are polynomial in $\mathbf{X}$.
On a neighborhood of the compact feasible set its determinant is
positive, so $C_h(\mathbf{X})=\mathbf{F}^T\mathbf{A}(\mathbf{X})^{-1}\mathbf{F}$ is a smooth rational function.
The phase energy is polynomial and $\Kset_h$ is polyhedral.
Thus $f_h$ is proper, lower semicontinuous, and semialgebraic,
and is continuous relative to its closed domain $\Kset_h$;
the standard nonsmooth KL theorem gives a power inequality.
A finite cover of the compact set $\mathcal L$ gives
\cref{eq:KL}, choosing the largest of finitely many exponents
and restricting the energy range to be below one.
Smoothness on a neighborhood of $\Kset_h$ bounds the Hessian,
so $\mathbf{g}$ is Lipschitz there. Apply \cref{thm:whole-sequence}.
\end{proof}

No isolated-stationary-point hypothesis is needed in this corollary.
For arbitrary positive $C^2$ laws without a KL assumption, the
unconditional conclusion remains \cref{thm:cluster}.
As a simpler alternative, that theorem and vanishing increments also
give whole-sequence convergence if the KKT set at level $E_\infty$
is finite: eventually the iterates cannot move between disjoint
small neighborhoods of finitely many separated points.

\begin{remark}[Extensions to related models]
\label{rem:extensions}
Multiple fixed load cases are covered by summing the individual
compliance certificates with nonnegative weights; each load requires
one state right-hand side with the same stiffness matrix.
The complementary-energy construction also applies to smooth, uniformly
positive definite tensor-valued material interpolation, provided
computable curvature bounds for the inverse constitutive law are
available. The same algebraic argument covers fixed-load, self-adjoint diffusion
compliance models with a coercive discrete factorization
$\mathbf{A}(\mathbf{X})=\mathbf{G}^T\mathbf{D}(\mathbf{X})\mathbf{G}$,
where $\mathbf{G}$ is fixed and $\mathbf{D}$ has positive definite
local blocks. If both stiffness and design-dependent loads are
affine, \cref{eq:exact-affine} remains applicable with
$\mathbf{r}=\mathbf{F}'(\mathbf{X})[\mathbf{d}]
-\mathbf{A}'(\mathbf{X})[\mathbf{d}]\mathbf{U}$.
The certificate based on $\mu$ then needs one additional
current-matrix sensitivity solve; the fixed-load coefficient
$\beta$ cannot be used unchanged.
These extensions retain the corresponding coercivity and regularity
requirements.
\end{remark}

\begin{remark}[When small relaxation parameters occur]
\label{rem:small-steps}
Small steps can arise when the positive remainder bound is large
relative to the predicted decrease $s_n$, or when the tangent guard
imposes a small cap. The simple rules
\cref{eq:simple-tangent,eq:reciprocal-step} have the form
$\theta_{\mathrm{simple}}=\min\{t,(1-\eta)s/Q\}$ for $Q>0$;
the rational refinement may permit a larger step.
Large material contrast, high current strain energies, or
conservative elastic bounds can increase $Q/s$.
On quasi-uniform meshes, the phase-gradient curvature in the mass
metric has an upper bound of order $\gamma\eps h^{-2}$, so mesh
refinement may make the certificate more restrictive. For potentials with positive
curvature, small $\eps$ can amplify the contribution
$\gamma\psi_0''/\eps$; the double-obstacle finite part instead has
negative curvature, so this particular restriction does not follow
from small $\eps$ alone. A vanishing projected direction does not
itself force the relaxation parameter to vanish:
\cref{thm:step-lower} gives $\theta_n\ge\theta_*>0$ for the fixed
discrete problem under its stated assumptions. This lower bound
may nevertheless deteriorate with mesh size or material contrast.
\end{remark}

\section{Numerical experiments}
\label{sec:numerics}

This section assesses the numerical performance of the explicit
energy certificates for compliance optimization. We first compare
different step-size strategies on a rectangular cantilever with
affine and SIMP material interpolation. We then examine the
influence of the interface width and the projection parameter, and
test the method on an L-shaped domain and for a positive concave
material law. The emphasis is on computational work required to
attain a prescribed discrete stationarity tolerance, rather than
on the number of accepted updates alone. In particular, unsuccessful
runs are retained in the comparison and are not treated as
converged solutions.

\subsection{Discretization and computational settings}
\label{sec:num-setup}

All examples use two-dimensional linear elasticity under plane
stress, with zero body force and fixed boundary tractions.
Continuous piecewise affine finite elements are employed for both
the phase field and the displacement components; the phase-field
inner product is mass lumped, and positive vertex quadrature is
used in the material-dependent elastic stiffness matrix.
The discrete reduced objective is the original energy
\cref{eq:discrete-energy}, with the double-obstacle potential
having finite part $\psi_0(\phi)=\phi(1-\phi)$ on $[0,1]$.
The box constraint is enforced by the feasible set rather than
by a penalty. For the affine and SIMP tests, the material law is
\[
 c(\phi)=\delta+(1-\delta)\phi^p,\qquad
 \delta=E_{\mathrm{void}}/E_{\mathrm{solid}},\qquad p=1,3.
\]
Here $\Cmat_0$ is the plane-stress elasticity tensor of the solid,
with Poisson ratio $0.3$. Unless stated otherwise, the parameters
in the supplied input files are
\[
 \begin{gathered}
 E_{\mathrm{solid}}=10^3,\qquad E_{\mathrm{void}}=1,\qquad
 \eps=0.08,\qquad \gamma=10^{-5},\\
 \alpha=10^3,\qquad \eta=0.5,\qquad \nu=0.5,\qquad
 m_0=0.4|\Omega|.
 \end{gathered}
\]
The symbol $\nu$ in the step-size formula refers to the positivity
guard and is distinct from the Poisson ratio. All comparisons
within a given discrete problem employ the same initial design
\begin{equation}
 X_i^0=0.4+0.015\left(f_i-
 \frac{\sum_j m_j f_j}{\sum_j m_j}\right),\qquad
 \begin{aligned}
 f_i={}&\cos\left(2\pi\frac{x_i-x_{\min}}{L_x}\right)\\[-1mm]
       &\times\cos\left(2\pi\frac{y_i-y_{\min}}{L_y}\right),
 \end{aligned}
 \label{eq:num-initial}
\end{equation}
where $L_x=x_{\max}-x_{\min}$ and $L_y=y_{\max}-y_{\min}$.
The subtraction of the lumped mean ensures that the initial
design has the prescribed material volume on each mesh.

The calculations are implemented in ALBERTA~3 using a fixed
uniformly refined mesh in each run. The linear elasticity
systems are solved by PCG with shifted IC(0) preconditioning
and a true relative residual tolerance of $10^{-9}$ (the
preconditioner shift does not modify the original stiffness
matrix). The preceding accepted displacement is used to
initialize each trial solve, and an accepted trial displacement
is reused in the next iteration.

\paragraph{Step-size strategies.}
We compare the following five variants of the same lumped-metric
projected descent direction:
\begin{itemize}
 \item \textsf{PG-A}: a projected-gradient Armijo backtracking
 method, starting at $\theta=1$ and reducing the trial step by
 a factor of $1/2$ until the original reduced objective satisfies
 the sufficient-decrease condition;
 \item \textsf{T0}: the constant-denominator tangent step
 given by \cref{eq:simple-tangent}, with $\bar\mu=\beta$;
 \item \textsf{T}: the explicit rational-root step
 given by \cref{eq:rational-step}, with $\bar\mu=\beta$ and the
 same tangent cap as \textsf{T0};
 \item \textsf{R}: the reciprocal-curvature certificate
 in \cref{eq:reciprocal-step};
 \item \textsf{TR}: the combined certificate
 $\theta_n=\max\{\theta_T^n,\theta_R^n\}$ in
 \cref{eq:max-candidates}.
\end{itemize}
The affine tangent certificate uses the full admissible cap,
whereas the SIMP tangent certificate uses the positivity guard
in \cref{eq:tangent-cap}. \textsf{PG-A} is a matched-direction
reference within the projected-gradient framework of
\cite{BlankRupprecht2017}, not a reproduction of the full
variable-metric algorithm in that work. The four certified
variants use no trial-equilibrium or sensitivity solve.

\paragraph{Stationarity measure and cost accounting.}
Let $\mathbf g$ denote the lumped-metric gradient introduced in
\cref{eq:projection}. The common stationarity measure is
\begin{equation}
 \begin{gathered}
 \mathbf d_*^n=P_{\Kset_h}^{\mathbf M}
       (\mathbf X^n-\alpha_*\mathbf g(\mathbf X^n))-\mathbf X^n,
 \qquad
 R_n=\frac{\|\mathbf d_*^n\|_{\mathbf M}}{\alpha_*},
 \qquad \widehat R_n=R_n/R_0,\\
 e_m^n=\frac{|\mathbf w^T\mathbf X^n-m_0|}{|\Omega|},
 \qquad e_b^n=\max_i\{0,-X_i^n,X_i^n-1\}.
 \end{gathered}
 \label{eq:num-diagnostics}
\end{equation}
The runs stop when $\widehat R_n\le 10^{-4}$, or when
$2\times10^4$ accepted updates have been performed. When
$R_0=0$, the initial state is stationary and no update is needed.
Importantly, the reference parameter $\alpha_*=10^3$ is fixed
even in the tests in which the actual projection parameter
$\alpha$ varies. Thus a small relaxed update alone does not
constitute convergence, and the stopping test remains comparable
across the projection-parameter study.

We denote the number of accepted updates and rejected trial
states by $N_{\mathrm{it}}$ and $N_{\mathrm{rej}}$, respectively.
Since the accepted trial displacement is retained, the state-solve
count in the reported runs is
\[
 N_{\mathrm{state}}=1+N_{\mathrm{it}}+N_{\mathrm{rej}}.
\]
The initial solve is included, and rejected trials are not
discounted. No sensitivity solves are employed. In particular,
$N_{\mathrm{state}}=1+N_{\mathrm{it}}$ for \textsf{T0},
\textsf{T}, \textsf{R}, and \textsf{TR}. The recorded
optimization wall time includes matrix assembly, linear solves,
preconditioning, projection, and certificate evaluation or
trial searches; mesh initialization, file output, and separate
diagnostic scans are excluded. The times below are the individual
recorded run times, not medians over repeated timings.
Terminal energies are normalized by $E_0=\E_h(\mathbf X^0)>0$
for the corresponding discrete problem.
The abbreviations LSF and MI denote line-search failure and
the maximum iteration limit, respectively.

\subsection{Example 1: rectangular cantilever}
\label{sec:num-beam}

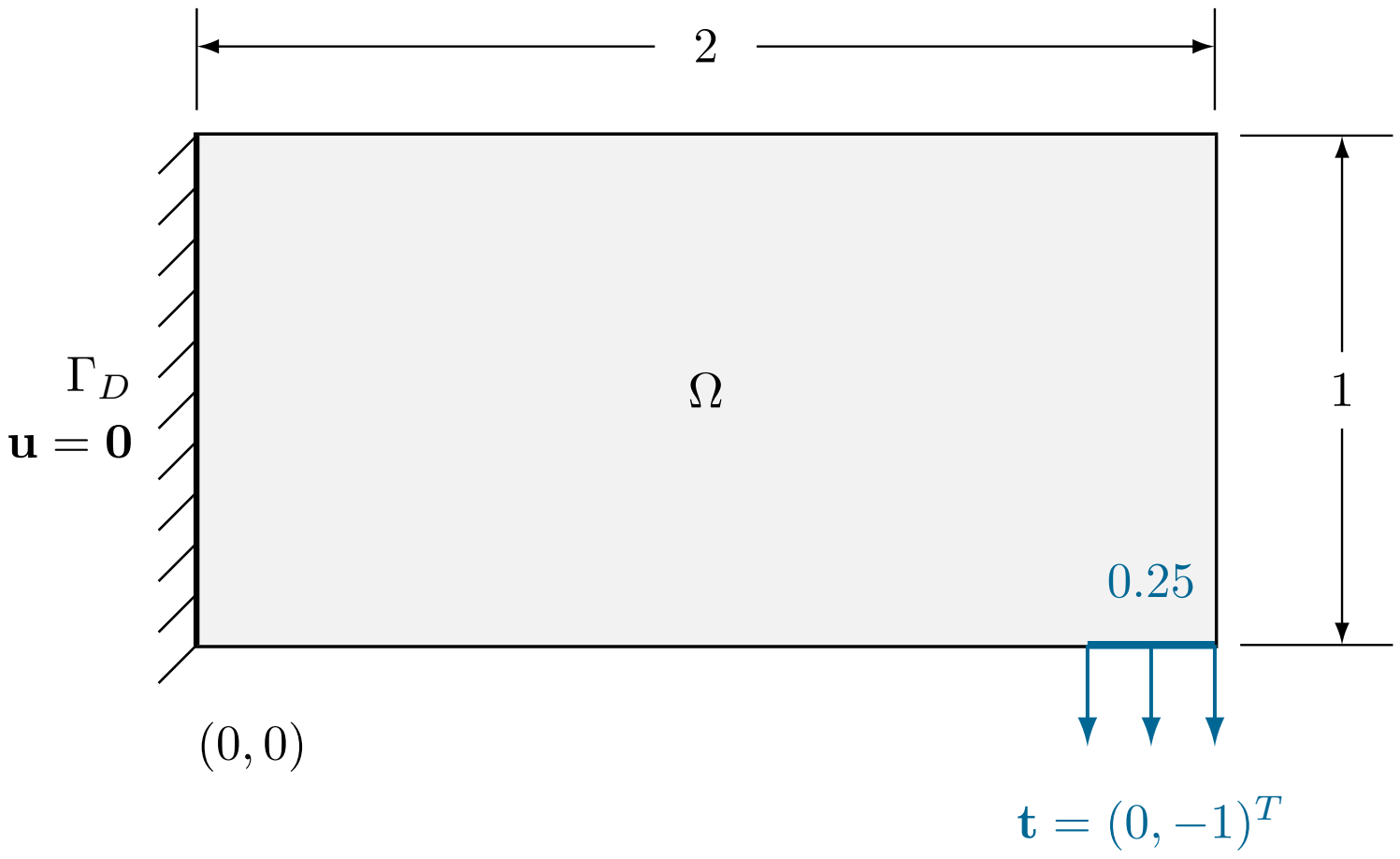
\begin{figure}[H]
\centering
\begingroup
\setlength{\unitlength}{0.9mm}
\small
\begin{picture}(126,73)
  \put(20,19){\color{black!5}\rule{80\unitlength}{40\unitlength}}
  \linethickness{0.65pt}
  \put(20,19){\framebox(80,40){}}
  \linethickness{1.1pt}
  \put(20,19){\line(0,1){40}}
  \linethickness{0.5pt}
  \multiput(17,16)(0,4){11}{\line(1,1){3}}
  \put(15,40){\makebox(0,0)[r]{$\Gamma_D$}}
  \put(15,35){\makebox(0,0)[r]{$\mathbf{u}=\mathbf{0}$}}
  \put(60,39){\makebox(0,0){$\Omega$}}
  {\color{MidnightBlue}
   \linethickness{1.6pt}
   \put(90,19){\line(1,0){10}}
   \linethickness{0.75pt}
   \multiput(90,19)(5,0){3}{\vector(0,-1){8}}
   \put(95,5){\makebox(0,0){$\mathbf{t}=(0,-1)^T$}}
   \put(95,24){\makebox(0,0){$0.25$}}
  }
  \linethickness{0.45pt}
  \put(20,61){\line(0,1){8}}
  \put(100,61){\line(0,1){8}}
  \put(56,66){\vector(-1,0){36}}
  \put(64,66){\vector(1,0){36}}
  \put(60,66){\makebox(0,0){$2$}}
  \put(102,19){\line(1,0){12}}
  \put(102,59){\line(1,0){12}}
  \put(110,36){\vector(0,-1){17}}
  \put(110,42){\vector(0,1){17}}
  \put(110,39){\makebox(0,0){$1$}}
  \put(20,11){\makebox(0,0)[l]{$(0,0)$}}
\end{picture}
\endgroup
\caption{Example~1: geometry and boundary conditions of the
rectangular cantilever. The left edge is clamped; the nonzero
downward traction acts on the bottom segment
$[1.75,2]\times\{0\}$. The remaining free boundary is traction-free.}
\label{fig:beam-geometry}
\end{figure}

Let $\Omega=(0,2)\times(0,1)$, with both displacement components
clamped on the left edge. The constant traction
$\mathbf t=(0,-1)^T$ is imposed on the fixed boundary segment
$[1.75,2]\times\{0\}$ and vanishes elsewhere on the free boundary.
Its total vertical resultant is $-0.25$ per unit thickness.
The four-triangle macro mesh is uniformly refined six times,
yielding $16\,384$ triangles and $8\,385$ scalar vertices.
The prescribed volume is $m_0=0.8$. The geometry and boundary conditions are illustrated in \cref{fig:beam-geometry}.

\paragraph{Structure preservation.}
The relevant numerical checks are the maxima of $e_m^n$ and
$e_b^n$, the largest positive original-energy increment, and the
sufficient-decrease certificate discrepancy:
\begin{equation}
 \begin{aligned}
 e_{\mathrm{inc}}&=\max_n
 \frac{[\E_h(\mathbf X^{n+1})-\E_h(\mathbf X^n)]_+}{E_0},\\
 e_{\mathrm{cert}}&=\max_n
 \frac{[\E_h(\mathbf X^{n+1})-\E_h(\mathbf X^n)
                +\eta\theta_ns_n]_+}{E_0}.
 \end{aligned}
 \label{eq:num-energy-check}
\end{equation}
Here $[a]_+=\max(a,0)$ and $s_n=-\E_h'(\mathbf X^n)[\mathbf d^n]$.
The values are computed over accepted states with their own
equilibrium displacements, not from a frozen-state or auxiliary
energy. The true relative equilibrium residual is
$\|\mathbf A(\mathbf X^n)\mathbf U^n-\mathbf F\|_2/\|\mathbf F\|_2$.
\Cref{tab:numerics} reports the structural diagnostics of the
combined certificate (\textsf{TR}) for the affine ($p=1$) and
SIMP ($p=3$) material laws.
The maximum relative mass errors are of order $10^{-16}$, and
no box violation is detected in either run. For continuous
piecewise linear phase fields, the nodal box constraint also
implies the pointwise bound throughout each element.

\begin{table}[htbp]
\centering\small
\caption{Structural diagnostics of the combined certificate on the
rectangular cantilever.}
\label{tab:numerics}
\begin{tabular}{@{}lcc@{}}
\toprule
Diagnostic & $p=1$ & $p=3$\\
\midrule
Maximum relative mass error & $2.5950\times10^{-16}$ & $2.6495\times10^{-16}$\\
Maximum box violation & $0$ & $0$\\
Maximum positive energy increment (relative) & $4.0347\times10^{-10}$ & $0$\\
Maximum positive certificate residual (relative) & $4.3222\times10^{-10}$ & $1.9220\times10^{-12}$\\
Maximum accepted equilibrium residual & $9.9999\times10^{-10}$ & $9.9997\times10^{-10}$\\
Terminal relative KKT residual & $9.8385\times10^{-5}$ & $9.8810\times10^{-5}$\\
Terminal maximum displacement & $1.6067\times10^{-2}$ & $1.9030\times10^{-2}$\\
\bottomrule
\end{tabular}
\end{table}

For $p=3$, no positive increment of the original energy is
observed, whereas for $p=1$ the largest relative increment is
$4.0347\times10^{-10}$. The maximum relative discrepancies
in the sufficient-decrease certificate are $4.3222\times10^{-10}$
and $1.9220\times10^{-12}$, respectively. These small positive
quantities should be distinguished from the energy-dissipation
guarantee proved for exact equilibrium solves and exact
arithmetic. The accepted relative equilibrium residuals are
below $10^{-9}$ in both runs; inexact state solves and
floating-point arithmetic are possible sources of the observed
discrepancies. Both runs satisfy the prescribed relative KKT
tolerance of $10^{-4}$. The terminal maximum displacement
is of order $10^{-2}$ in each case.


\subsection{Comparison of the energy certificates}
\label{sec:num-ablation}

\Cref{tab:num-cost} presents the computational work and terminal
stationarity residual for the five step-size strategies.
The simplest tangent strategy \textsf{T0} and the improved
rational-root strategy \textsf{T} both reach the target
tolerance for each of the two material laws. For $p=1$, retaining
the dependence of the remainder bound on the trial step reduces
the state-solve count from $4293$ to $1485$, a reduction of
approximately $65.4\%$. For $p=3$, the corresponding reduction
is from $3102$ to $2048$, or approximately $34.0\%$.
Since the direction and the local tangent coefficient are
constructed in the same way, this comparison provides evidence
of the practical value of the rational-root step over the
constant-denominator simplification, without requiring any
additional global linear solve.

\begin{table}[htbp]
\centering\small
\caption{Comparison of step-size strategies for the rectangular
cantilever with affine and SIMP material interpolation.
All methods use the same prescribed relative KKT tolerance
$10^{-4}$ within each material law. MI and LSF indicate
nonconverged runs.}
\label{tab:num-cost}
\begin{tabular}{@{}llrrrrl@{}}
\toprule
$p$ & Method & $N_{\mathrm{it}}$ & $N_{\mathrm{rej}}$ &
$N_{\mathrm{state}}$ & $\widehat R_n$ & Status\\
\midrule
1 & PG-A & 573 & 3878 & 4452 & $6.5720\times10^{-4}$ & LSF\\
  & T0 & 4292 & 0 & 4293 & $9.5810\times10^{-5}$ & Converged\\
  & T  & 1484 & 0 & 1485 & $9.8385\times10^{-5}$ & Converged\\
  & R  & 20000 & 0 & 20001 & $9.9887\times10^{-1}$ & MI\\
  & TR & 1484 & 0 & 1485 & $9.8385\times10^{-5}$ & Converged\\
\midrule
3 & PG-A & 1385 & 5855 & 7241 & $2.6789\times10^{-4}$ & LSF\\
  & T0 & 3101 & 0 & 3102 & $9.9537\times10^{-5}$ & Converged\\
  & T  & 2047 & 0 & 2048 & $9.8925\times10^{-5}$ & Converged\\
  & R  & 20000 & 0 & 20001 & $9.5392\times10^{-2}$ & MI\\
  & TR & 2042 & 0 & 2043 & $9.8810\times10^{-5}$ & Converged\\
\bottomrule
\end{tabular}
\end{table}

For $p=1$, \textsf{TR} and \textsf{T} have identical reported
iteration counts and terminal residuals. For $p=3$, the
combination saves only five accepted updates relative to
\textsf{T}. Hence the rational tangent estimate accounts for
most of the observed improvement in these two examples. The
combination is useful as a way of retaining the better of two
certificates at a given state, but these data do not establish
a substantial additional efficiency gain from that choice.
The frequency of $\theta_R>\theta_T$ and the min/median/max
accepted steps would allow the relative contribution of the
two certificates to be quantified more directly.

The reciprocal-only method \textsf{R} reaches the iteration
limit in both tests. In particular, the terminal residual for
affine interpolation is still $0.99887$ of its initial value.
This behavior is consistent with the conservativeness of using
the maximum reciprocal curvature on the entire predicted
segment. Indeed, for $p=1$ the curvature of $1/c$ at the void
endpoint is $2(1-\delta)^2/\delta^3$, approximately
$1.996\times10^9$ at the chosen contrast. If a predicted
endpoint lies at zero density, this large curvature can enter
the bound even when the accepted displacement along the design
direction is very small. The results show that the practical
behavior of an explicit energy certificate depends on its
sharpness, not merely on its mathematical validity. The precise
cause and magnitude of the step restrictions should be checked
against the logged individual step candidates and remainder
coefficients.

The observed Armijo runs terminate at relative residuals
$6.57\times10^{-4}$ and $2.68\times10^{-4}$, respectively.
Their rejected-trial fractions among all trial solves are
approximately $87.1\%$ and $80.9\%$. This illustrates the
cost that can arise in a reference implementation which restarts
backtracking at the unit step. However, the reference does not
reach the target KKT tolerance. Its recorded cost must therefore
not be used to claim a speedup at matched terminal accuracy.
Moreover, with finite-precision equilibrium solves, sufficiently
small differences of the reduced energy may be difficult to
resolve in a strict Armijo test. The available terminal
statistics alone do not establish this as the cause of the
observed failures. A tighter equilibrium tolerance and the final
trial logs are needed to distinguish inexact-energy effects
from other possible causes. This caveat is particularly relevant
because exact-arithmetic sufficient-decrease certificates and
finite-precision energy evaluations are not identical notions.

A useful additional sharpness diagnostic, independent of the
different optimization trajectories, is the actual directional
remainder at a common state and direction,
\begin{equation}
 B_{\mathrm{act}}(\theta)=
 \frac{C_h(\mathbf X+\theta\mathbf d)-C_h(\mathbf X)
                  -\theta C_h'(\mathbf X)[\mathbf d]}{\theta^2}.
 \label{eq:num-actual-remainder}
\end{equation}
This can be compared with $\beta/(1-\rho\theta)$ on the
admissible tangent interval and with $\brec$ on the feasible
segment. Such diagnostic runs are not part of the algorithmic
cost in \cref{tab:num-cost}. No quantitative remainder-gap
or step-distribution result is asserted here without the
corresponding diagnostic records.

\subsection{Joint mesh--interface refinement and projection scale}
\label{sec:num-robust}

We next study two parameter variations for the SIMP law with
$p=3$, using the combined strategy \textsf{TR}. We distinguish
the joint refinement of the interface width and the mesh from
varying the algorithmic projection parameter at a fixed
discrete optimization problem.

\paragraph{Joint refinement of the interface width and the mesh.}
For the rectangular cantilever, we reduce $\eps$ from $0.08$
to $0.04$ while increasing the uniform refinement level from
$6$ to $7$. The characteristic square-grid spacing is
$h=2^{-\ell}$, so that $h/\eps$ remains approximately $0.1953$.
All other model and algorithm parameters are kept fixed,
including the modulus ratio $\delta=10^{-3}$ and
$\alpha=10^3$.

\begin{table}[htbp]
\centering\small
\caption{Joint refinement of the interface width and the mesh
for $p=3$ with the combined certificate. Both runs attain
the prescribed stationarity tolerance.}
\label{tab:num-sweep}
\begin{tabular}{@{}rrrrrrr@{}}
\toprule
$\eps$ & Triangles & $N_{\mathrm{it}}$ &
$N_{\mathrm{state}}$ & Time (s) & $\E_h/E_0$ & $\widehat R_n$\\
\midrule
0.08 & 16384 & 2042 & 2043 & 1262.118 & 0.140293 & $9.8810\times10^{-5}$\\
0.04 & 65536 & 5726 & 5727 & 29913.051 & 0.133583 & $9.9385\times10^{-5}$\\
\bottomrule
\end{tabular}
\end{table}

As shown in \cref{tab:num-sweep}, the algorithm reaches the
target residual on both meshes without rejected trial solves.
The finer computation requires about $2.80$ times as many
state solves and $23.70$ times the recorded optimization wall
time. Thus the absence of trial-state solves persists under
this refinement, but the overall computational cost increases
considerably. The average recorded optimization time per state
solve, including the other work in the outer algorithm, also
increases. Without the accumulated PCG iteration counts and
step-size statistics, this increase cannot be attributed solely
to conditioning of the linear systems or to a particular
step-size restriction. The normalized terminal objective
decreases from $0.140293$ to $0.133583$. Because both the
mesh and $\eps$ change, these ratios refer to different
discrete objectives and initial energies. They neither establish
a spatial convergence rate nor demonstrate monotone improvement
of a common fixed-interface objective.

\paragraph{Influence of the projection scale.}
At the baseline mesh with $16\,384$ triangles and
$\eps=0.08$, we compare $\alpha=10^3$ and $10^4$.
The reference projection parameter in \cref{eq:num-diagnostics}
is kept at $\alpha_*=10^3$ in both runs.

\begin{table}[htbp]
\centering\small
\caption{Sensitivity to the projection parameter for $p=3$,
$\eps=0.08$, and $16\,384$ triangles using \textsf{TR}.}
\label{tab:num-alpha}
\begin{tabular}{@{}rrrrrr@{}}
\toprule
$\alpha$ & $N_{\mathrm{it}}$ & $N_{\mathrm{state}}$ &
Time (s) & $\E_h/E_0$ & $\widehat R_n$\\
\midrule
$10^3$ & 2042 & 2043 & 1262.118 & 0.140293 & $9.8810\times10^{-5}$\\
$10^4$ & 2423 & 2424 & 1523.280 & 0.139029 & $5.9021\times10^{-5}$\\
\bottomrule
\end{tabular}
\end{table}

Both runs converge according to the same relative stationarity
criterion. Increasing the predictor scale by a factor of ten
increases the state-solve count by about $18.6\%$ and the
recorded optimization time by about $20.7\%$.
The larger scale gives a slightly lower terminal normalized
objective, but it is slower under the prescribed stopping
criterion. Since the objective is nonconvex, different
projected-descent trajectories need not approach the same
stationary point. The comparison also shows why the predictor
scale should not be identified with the accepted relaxation
parameter: a larger predicted displacement can require a
more restrictive admissible relaxation. For these two runs,
$\alpha=10^3$ is the less expensive choice. No globally optimal
projection scale is inferred from this two-point comparison.

The present parameter data consist of the two joint-refinement
runs and the two projection-scale runs reported above.
Independent spatial refinement at fixed $\eps$, smaller
material stiffness ratios, the additional scale $\alpha=10^2$,
and the optional $\eps=0.02$ refinement are not included in
these reported results. Consequently, the data do not support
claims of mesh-independent or contrast-independent computational
efficiency.

\subsection{Example 2: L-shaped cantilever and concave material law}
\label{sec:num-lshape}

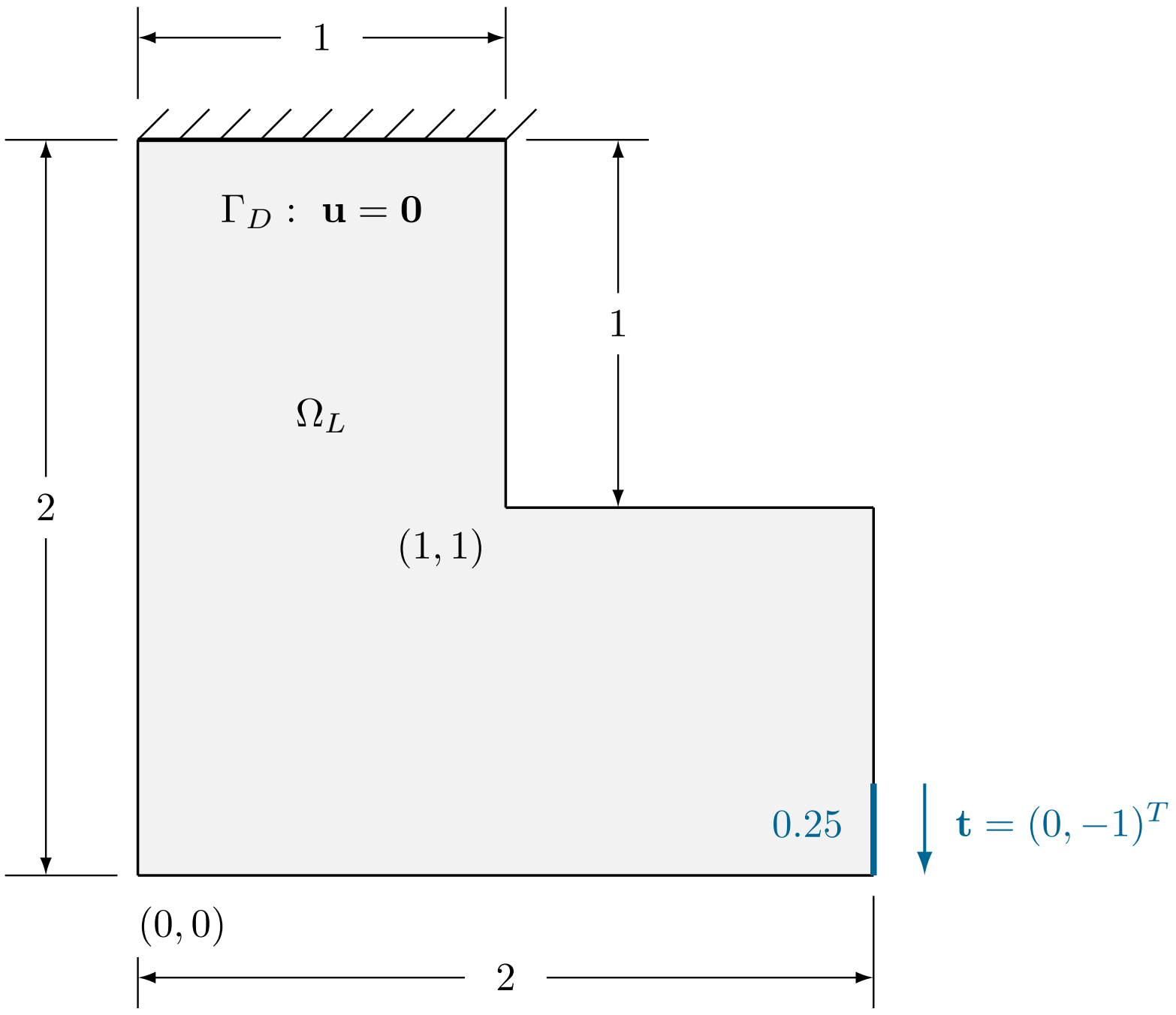
\begin{figure}[H]
\centering
\begingroup
\setlength{\unitlength}{0.9mm}
\small
\begin{picture}(138,105)
  \put(23,15){\color{black!5}\rule{72\unitlength}{36\unitlength}}
  \put(23,50){\color{black!5}\rule{36\unitlength}{37\unitlength}}
  \linethickness{0.65pt}
  \put(23,15){\line(1,0){72}}
  \put(95,15){\line(0,1){36}}
  \put(59,51){\line(1,0){36}}
  \put(59,51){\line(0,1){36}}
  \put(23,87){\line(1,0){36}}
  \put(23,15){\line(0,1){72}}
  \linethickness{1.1pt}
  \put(23,87){\line(1,0){36}}
  \linethickness{0.5pt}
  \multiput(23,87)(4,0){10}{\line(1,1){3}}
  \put(41,80){\makebox(0,0){$\Gamma_D:\ \mathbf{u}=\mathbf{0}$}}
  \put(41,60){\makebox(0,0){$\Omega_L$}}
  \put(57,47){\makebox(0,0)[r]{$(1,1)$}}
  \put(23,10){\makebox(0,0)[l]{$(0,0)$}}
  {\color{MidnightBlue}
   \linethickness{1.6pt}
   \put(95,15){\line(0,1){9}}
   \linethickness{0.75pt}
   \put(100,24){\vector(0,-1){9}}
   \put(103,20){\makebox(0,0)[l]{$\mathbf{t}=(0,-1)^T$}}
   \put(92,20){\makebox(0,0)[r]{$0.25$}}
  }
  \linethickness{0.45pt}
  \put(23,2){\line(0,1){5}}
  \put(95,2){\line(0,1){11}}
  \put(55,5){\vector(-1,0){32}}
  \put(63,5){\vector(1,0){32}}
  \put(59,5){\makebox(0,0){$2$}}
  \put(10,15){\line(1,0){11}}
  \put(10,87){\line(1,0){11}}
  \put(14,48){\vector(0,-1){33}}
  \put(14,54){\vector(0,1){33}}
  \put(14,51){\makebox(0,0){$2$}}
  \put(23,91){\line(0,1){9}}
  \put(59,91){\line(0,1){9}}
  \put(37,97){\vector(-1,0){14}}
  \put(45,97){\vector(1,0){14}}
  \put(41,97){\makebox(0,0){$1$}}
  \put(61,87){\line(1,0){12}}
  \put(70,66){\vector(0,-1){15}}
  \put(70,72){\vector(0,1){15}}
  \put(70,69){\makebox(0,0){$1$}}
\end{picture}
\endgroup
\caption{Example~2: geometry and boundary conditions of the
L-shaped cantilever. The top edge $[0,1]\times\{2\}$ is clamped;
the downward traction acts on the vertical segment
$\{2\}\times[0,0.25]$ of the lower right edge. The remaining
free boundary is traction-free.}
\label{fig:lshape-geometry}
\end{figure}

\paragraph{L-shaped cantilever.}
To test the method in a different geometry, we consider
\[
 \Omega_L=((0,2)\times(0,1))\cup((0,1)\times(0,2)).
\]
The top edge $[0,1]\times\{2\}$ is clamped, and the traction
$\mathbf t=(0,-1)^T$ is applied on the segment
$\{2\}\times[0,0.25]$, with zero traction on the remaining
free boundary. The area is $3$ and the fixed material volume
is $m_0=1.2$. A six-triangle macro mesh is refined six times,
yielding $24\,576$ triangles. We employ $p=3$ and the other
baseline parameters of \cref{sec:num-setup}. The reentrant
corner provides a more demanding geometry than the rectangular
cantilever and produces a different stress distribution. The computational domain and loading configuration are shown in \cref{fig:lshape-geometry}.

\begin{table}[htbp]
\centering\small
\caption{L-shaped cantilever: computational results for $p=3$
on a mesh with $24\,576$ triangles. LSF denotes failure of
the Armijo line search before reaching the prescribed tolerance.}
\label{tab:num-lshape-results}
\begin{tabular}{@{}lrrrrrl@{}}
\toprule
Method & $N_{\mathrm{it}}$ & $N_{\mathrm{state}}$ & Time (s)
& $\E_h/E_0$ & $\widehat R_n$ & Status\\
\midrule
PG-A & 675 & 3841 & 5115.069 & 0.119704 & $1.1518\times10^{-4}$ & LSF\\
TR & 2511 & 2512 & 3537.805 & 0.119462 & $9.9392\times10^{-5}$ & Converged\\
\bottomrule
\end{tabular}
\end{table}

The results in \cref{tab:num-lshape-results} indicate that the
combined certificate attains the prescribed tolerance after
$2511$ accepted updates with $2512$ state solves. The Armijo
reference, by contrast, terminates after $675$ accepted updates
and $3841$ state solves, at a residual just above the required
tolerance. Its state-solve count includes $3165$ rejected
trial solves beyond the initial and accepted-state solves.
The terminal recorded state-solve count and wall time of
\textsf{TR} are approximately $34.6\%$ and $30.8\%$ lower,
respectively, than those of the terminated reference run.
These are descriptive comparisons of the observed runs,
not a speedup measured at a common attained accuracy.
The terminal objective ratios are close, with values of
$0.119462$ and $0.119704$. This example demonstrates that the
certified algorithm can reach the prescribed stationarity
threshold on the nonrectangular geometry without trial-state
elasticity solves; it does not establish convergence to a
global optimum.

\paragraph{Positive concave material interpolation.}
We finally consider the rectangular domain of
\cref{sec:num-beam} and the positive material law
\[
 c(t)=\delta+(1-\delta)(2t-t^2),\qquad 0\le t\le1.
\]
The law has the same endpoint stiffnesses as the previous
interpolations, but $c''(t)=-2(1-\delta)<0$. The convex
tangent-minorization argument is therefore not applicable.
The reciprocal-curvature certificate of Section~5 remains
valid. In fact, for $r(t)=1/c(t)$,
\[
 r''(t)=\frac{2[c'(t)]^2}{c(t)^3}
            +\frac{2(1-\delta)}{c(t)^2}.
\]
Since $c$ is increasing and $c'$ is nonnegative and decreasing,
$r''$ is nonincreasing on $[0,1]$, and the maximum on a local
interval $I_q$ is evaluated at its lower endpoint. The
comparison employs \textsf{R} and \textsf{PG-A}, using the
baseline mesh and parameters. This is a test of the general
positive-material extension, rather than a claim of improved
physical material interpolation.

\begin{table}[htbp]
\centering\small
\caption{Positive concave material interpolation on the
rectangular cantilever ($16\,384$ triangles).
Neither method attains the prescribed stationarity tolerance
within the reported run.}
\label{tab:num-concave}
\begin{tabular}{@{}lrrrrrl@{}}
\toprule
Method & $N_{\mathrm{it}}$ & $N_{\mathrm{state}}$ & Time (s)
& $\E_h/E_0$ & $\widehat R_n$ & Status\\
\midrule
PG-A & 479 & 5275 & 1679.056 & 0.830897 & $4.5242\times10^{-4}$ & LSF\\
R & 20000 & 20001 & 5022.024 & 0.999923 & $9.9983\times10^{-1}$ & MI\\
\bottomrule
\end{tabular}
\end{table}

\Cref{tab:num-concave} reveals a significant computational
limitation of the reciprocal-curvature certificate. After
$20\,000$ accepted updates, the normalized energy of \textsf{R}
has only decreased to $0.999923$, while its relative projected
residual remains $0.99983$. The Armijo reference achieves a
larger decrease of the original objective in fewer state
solves, but also fails before the prescribed tolerance is
reached. Thus the present experiment does not demonstrate
practical convergence for the concave law. It shows that a
certificate applicable to a broad class of materials can be
too conservative to yield an efficient procedure.

A plausible explanation is the factor $c^{-3}$ in the
reciprocal curvature. For the concave law, its value at the
void endpoint is
\[
 r''(0)=\frac{8(1-\delta)^2}{\delta^3}
              +\frac{2(1-\delta)}{\delta^2},
\]
which is of order $10^9$ at $\delta=10^{-3}$. The maximum
over the complete predicted interval may accordingly exceed
the curvature encountered by a short accepted step by several
orders of magnitude. An actual step-size and bound-gap
diagnostic would be needed to verify this mechanism along the
computed iterates. The observed slow progress does not
contradict the fixed-mesh asymptotic convergence theory,
which provides no uniform rate for this contrast and parameter
regime. A sharper step-dependent complementary-energy
majorant, rather than a full-interval curvature maximum,
is a natural direction for further algorithmic improvement.

\paragraph{Summary of the numerical findings.}
The experiments support the usefulness of the rational
tangent certificate for the convex affine and SIMP material
laws. In particular, it substantially reduces the number of
state solves relative to its simpler tangent counterpart,
while requiring no rejected trial-state solves. The combined
variant attains the prescribed tolerance in the reported
mesh--interface and L-shaped tests. Its cost nevertheless
increases on the finer mesh, and the reciprocal-only certificate
exhibits severe stagnation in the present concave-material test.
These observations delimit the practical scope of the
implementation without weakening the exact-arithmetic
energy and feasibility guarantees established above.

\section{Conclusions}
The proposed construction combines a feasible mass-metric
projected direction with explicitly certified energy control.
For fixed loads, local current-state information bounds the
finite-step compliance change, so step selection needs no
trial elasticity solve. Signed phase curvature and local
reciprocal curvature sharpen the certificate; the rational
step is the largest permitted by its chosen majorant and cap.
Positive convex nonlinear interpolation, including SIMP,
admits a tangent-stiffness proof without an added material
second-derivative penalty. General positive $C^2$ scalar
interpolation is covered by a complementary-energy bound.

At a fixed mesh, the algorithm is well defined, preserves
the exact box and mass constraints, and decreases the original
discrete energy. The projected residual tends to zero and
all cluster points are KKT. For integer SIMP with the
polynomial obstacle finite part or double well, a two-point
KL argument proves finite length and convergence to one
KKT point. The reported calculations illustrate the practical advantage of
the rational-root step over its simpler tangent counterpart in
affine and SIMP tests. They also identify the conservativeness
of the current reciprocal-curvature certificate, particularly for
the concave interpolation, and the increase of cost on finer meshes.
Further numerical comparison with Armijo at matched attained
accuracy is needed in view of the observed line-search failures.
The tradeoff between inexpensive outer steps and the sharpness
of their energy certificates motivates further work on
step-dependent complementary-energy bounds, certified inexact
solves, adaptive meshes, and nonlinear design-dependent loads.

\appendix
\section{A small history space sharpens the one-state coefficient}
\label{sec:history}
Assume fixed loads and a fixed strain map $\mathbf{G}$.
At previous exact equilibria, store a few quadrature stress
vectors $\boldsymbol{\Sigma}^k=\mathbf{D}(\mathbf{X}^k)\mathbf{G}\mathbf{U}^k$.
Their equilibrium identity is $\mathbf{G}^T\boldsymbol{\Sigma}^k=\mathbf{F}$.
At the current state, form columns
$\mathbf{H}_j=\boldsymbol{\Sigma}^{k_j}-\boldsymbol{\Sigma}_{\mathbf{X}}$ of a small matrix $\mathbf{H}$.
Then $\mathbf{G}^T\mathbf{H}=0$. With $\boldsymbol{\tau}_0$ from \cref{eq:beta-matrix},
every $\boldsymbol{\tau}_0+\mathbf{H}\boldsymbol{\zeta}$ remains equilibrated for the sensitivity
residual $\mathbf{r}=-\mathbf{B}\mathbf{U}$.

\begin{proposition}[History-refined upper bound]
\label{prop:history}
Discard linearly dependent columns in the $\mathbf{D}^{-1}$ metric.
With
\[
 \mathbf{B}_{\rm hist}=\mathbf{H}^T\mathbf{D}^{-1}\mathbf{H},\qquad \mathbf{v}=\mathbf{H}^T\mathbf{D}^{-1}\boldsymbol{\tau}_0,
\]
define
\begin{equation}
 \beta_H=\beta-\mathbf{v}^T\mathbf{B}_{\rm hist}^{-1}\mathbf{v}
       =\min_{\boldsymbol{\zeta}}\norm{\boldsymbol{\tau}_0+\mathbf{H}\boldsymbol{\zeta}}_{\mathbf{D}^{-1}}^2 .
 \label{eq:history}
\end{equation}
Then
$\mu\le\beta_H\le\beta$.
Thus $\bar\mu=\beta_H$ is a valid tangent certificate,
requiring only local inner products and a small dense
linear system.
\end{proposition}
\begin{proof}
Expand the quadratic in $\boldsymbol{\zeta}$:
$\beta+2\mathbf{v}^T\boldsymbol{\zeta}+\boldsymbol{\zeta}^T\mathbf{B}_{\rm hist}\boldsymbol{\zeta}$.
Its minimizer is $-\mathbf{B}_{\rm hist}^{-1}v$, proving the formula
and $\beta_H\le\beta$.
Every candidate satisfies $\mathbf{G}^T(\boldsymbol{\tau}_0+\mathbf{H}\boldsymbol{\zeta})=\mathbf{r}$;
the minimum principle in \cref{eq:beta-gap} gives
$\mu\le\beta_H$.
\end{proof}

Equivalently a pseudoinverse can handle dependent columns,
but a rank-revealing orthogonalization is convenient.
The refinement is optional and is not included in the baseline study in
\cref{sec:numerics}. Its value can approach $\mu$ when the
history captures the incompatible part of $\boldsymbol{\tau}_0$.
An uncorrected history cannot be used after changing the
mesh or loads, or with stresses failing exact discrete
equilibrium. Such cases require an additional residual
analysis.

\section{The continuous box--mass normal and its single multiplier}
\label{sec:continuum-normal}
This appendix justifies the representation of the box normal with
one nonnegative field multiplier when the normal belongs to $L^2$.
It does not assert additional regularity of the continuum elastic state.

\begin{proposition}[Normal decomposition with one box multiplier]
\label{prop:normal}
Let $a|\Omega|<m_0<b|\Omega|$ and
$\xi\in N_{\mathcal C_m}(\phi)\subset L^2(\Omega)$.
There exist a constant $\lambda\in\R$ and a function
$\mu\in L^2(\Omega)$ such that
\begin{equation}
 \xi=\lambda-\mu\chi'(\phi),\qquad
 \chi(\phi)\ge0,\quad \mu\ge0,\quad
 \mu\chi(\phi)=0\quad\text{a.e.}
 \label{eq:normal-one-multiplier}
\end{equation}
Conversely, every representation of this form defines an
$L^2$ normal to $\mathcal C_m$ at $\phi$.
\end{proposition}
\begin{proof}
Normality means that $\phi$ maximizes $\int_\Omega\xi v$
over $\mathcal C_m$. Let
$r=(m_0-a|\Omega|)/(b-a)\in(0,|\Omega|)$.
Select a finite quantile $\lambda$ with
$|\{\xi>\lambda\}|\le r\le|\{\xi\ge\lambda\}|$.
A feasible maximizer $v_*$ equals $b$ where $\xi>\lambda$,
equals $a$ where $\xi<\lambda$, and takes the required
value in $[a,b]$ on the level set $\{\xi=\lambda\}$.
Since $\phi$ is also a maximizer and has the same mass,
nonnegativity of $(\xi-\lambda)(v_*-\phi)$ implies
$\phi=b$ on $\{\xi>\lambda\}$ and
$\phi=a$ on $\{\xi<\lambda\}$, up to null sets.
Define the single box multiplier by
\[
 \mu(x)=\frac{|\xi(x)-\lambda|}{b-a}\,
 \mathbf 1_{\{\xi\ne\lambda\}}(x).
\]
Since $\xi\in L^2$ and $b-a>0$, we have $\mu\in L^2$.
At $\phi=b$, $-\mu\chi'(\phi)=(b-a)\mu=\xi-\lambda$;
at $\phi=a$, $-\mu\chi'(\phi)=-(b-a)\mu=\xi-\lambda$.
Elsewhere $\xi=\lambda$ and $\mu=0$. Thus
\cref{eq:normal-one-multiplier} holds.

Conversely, if $v\in\mathcal C_m$, mass cancellation gives
\[
 \int_\Omega\xi(v-\phi)\dd x
 =-\int_\Omega\mu\chi'(\phi)(v-\phi)\dd x\le0.
\]
Indeed, wherever $\mu>0$, complementarity forces
$\phi\in\{a,b\}$, and $-\chi'(\phi)(v-\phi)\le0$
for all $v\in[a,b]$.
Hence $\xi\in N_{\mathcal C_m}(\phi)$.
\end{proof}

The box has empty interior in the $L^2$ topology; this argument
does not rely on a false open-ball Slater condition.
Under the strong flow assumptions, integrating its equation yields
\[
 \lambda(t)=-\frac1{|\Omega|}
 \int_\Omega\bigl\{\nabla_{L^2}\E(\phi)-\mu\chi'(\phi)\bigr\}\dd x.
\]
The multiplier term must not be dropped when the box constraint
is active.

\end{document}